\documentclass[10pt,reqno,a4paper]{amsart}
\usepackage{amssymb,enumitem}

\numberwithin{equation}{section}
\newtheorem{theorem}{Theorem}[section]
\newtheorem{lemma}[theorem]{Lemma}
\newtheorem{proposition}[theorem]{Proposition}
\newtheorem{corollary}[theorem]{Corollary}
\theoremstyle{definition}
\newtheorem{example}[theorem]{Example}
\newcommand{\R}{\mathbb R}
\newcommand{\C}{\mathbb C}
\newcommand{\Q}{\mathbb Q}
\newcommand{\N}{\mathbb N}
\newcommand{\av}[1]{\langle #1\rangle}
\newcommand{\Div}{\operatorname{div}}
\newcommand{\tr}{\operatorname{tr}}
\newcommand{\dd}{d}

\begin{document}

\title[Cofactor rank and algebraic limit cycles]{Cofactor rank and algebraic limit cycles of planar polynomial vector fields}

\begin{abstract}
Let $X$ be a real planar polynomial vector field of degree $d\ge1$. Our main result shows that
if each of $k$ distinct irreducible invariant algebraic curves contains
a limit cycle, then the $k$ cofactors and the divergence of $X$ are linearly
independent. Therefore, at most $d(d+1)/2-1$ such curves contain
at least one limit cycle. We also prove that the existence of a polynomial inverse integrating factor
whose complex irreducible factors are all real up to constants excludes
limit cycles. Moreover, for quadratic vector fields, we apply the cofactor-rank theorem
to the classical conjecture that a real planar quadratic
polynomial vector field has at most one algebraic limit cycle.
Combining the rank theorem with time-average identities,
local restrictions at finite equilibria and equilibria at
infinity, and B\'ezout's theorem, we obtain an independent
proof that two algebraic limit cycles lying on distinct
irreducible invariant algebraic curves cannot be nested.
The single-curve case of the rank theorem, together with a
weighted divergence identity and an analysis of intersection
multiplicities at infinity, also allows us to exclude two
nonnested algebraic limit cycles on the same irreducible
invariant algebraic curve. Neither result requires a bound
on the degrees of the invariant algebraic curves or the
hyperbolicity of the limit cycles. Together with the known
nonexistence of two nonnested algebraic limit cycles on
distinct irreducible invariant algebraic curves, these results
reduce the uniqueness conjecture to a single remaining
configuration: two nested algebraic limit cycles on the
same irreducible invariant algebraic curve.
\end{abstract}

\begin{thanks}
{Partially supported by FCT/Portugal and the Recovery and Resilience Plan (PRR)
through projects UID/04459/2025 and
UID/PRR/04459/2025.}
\end{thanks}

\author{Luís Barreira}\author{Claudia Valls}
\address{Departamento de Matem\'atica, Instituto Superior T\'ecnico,
Universidade de Lisboa, 1049-001 Lisboa, Portugal}
\email{luis.barreira@tecnico.pt}
\email{claudia.valls@tecnico.pt}



\maketitle

\section{Introduction}

The problem of determining the number of limit cycles of planar
polynomial vector fields is a central question in the qualitative
theory of differential equations and is closely related to the
second part of Hilbert's sixteenth problem
\cite{DLA06,Gasull24}.
A~\emph{limit cycle} is an isolated periodic orbit, which is said to be
\emph{algebraic} if it is contained in an invariant algebraic curve. More
precisely, given a polynomial vector field $X$, a nonconstant polynomial $f\in\R[x,y]$ defines an \emph{invariant algebraic curve} when
\begin{equation}\label{eq:cofactor-def}
 X(f)=P f_x+Q f_y=K_f f,
\end{equation}
where $X=P\partial_x+Q\partial_y$, for some polynomial $K_f$ (the \emph{cofactor}). We also say that $f$ is an \emph{invariant polynomial}. Recall that a polynomial $f\in\R[x,y]$ is called
\emph{absolutely irreducible} if it is irreducible
over $\C$, that is, in $\C[x,y]$.
Two nonzero polynomials $f,g\in\R[x,y]$ are called
\emph{nonassociate} if $f\ne cg$ for every nonzero
constant $c\in\R$.
Nonassociate absolutely irreducible polynomials define
distinct algebraic curves over~$\C$.
Lemma~\ref{lem:abs-irr} explains why absolute
irreducibility is the appropriate condition in
our setting.
Let $d=\max\{\deg P,\deg Q\}\ge1$. Each cofactor $K_f$
and the divergence $\Div X=P_x+Q_y$ have degree at
most $d-1$ and hence belong to the same vector space
of dimension $d(d+1)/2$
(the space of polynomials in $x,y$ of degree at most~$d-1$).

We study how the presence of limit cycles on invariant
algebraic curves restricts the linear relations among
their cofactors and the divergence. Since the dimension
of this space depends only on the degree of the vector
field, and not on the degrees of the invariant curves,
such restrictions can provide bounds on the number of
distinct invariant algebraic curves containing limit
cycles, as well as further information on their dynamics.

Our main result, the cofactor-rank theorem, establishes
the following linear independence property.

\begin{theorem}\label{thm:rank-main}
Let $X$ be a real polynomial planar vector field and let
$F_1,\ldots,F_k\in\R[x,y]$, with $k\ge1$, be nonconstant, pairwise
nonassociate, absolutely irreducible invariant polynomials. If each
curve $F_i=0$ contains a limit cycle, then
\[
K_{F_1},\ldots,K_{F_k},\Div X
\]
are linearly independent over $\R$. Moreover, each cofactor $K_{F_i}$ has a zero in the bounded interior of every limit
cycle on $F_i=0$.
\end{theorem}

Here linear independence means that $a_1K_{F_1}+\cdots+a_kK_{F_k}+b\Div X\equiv0$, for some real constants $a_1,\ldots,a_k,b$, forces all the constants to vanish.
We emphasize that the theorem holds for polynomial vector fields of
arbitrary degree, without any restriction on the degrees
of the invariant curves, the relative positions of the
limit cycles or their hyperbolicity. As we shall see,
it provides restrictions on the number of invariant
algebraic curves containing limit cycles and on the
geometry and stability of algebraic limit cycles.
In particular, it yields restrictions on the possible
configurations of algebraic limit cycles in quadratic
systems.

An immediate consequence of Theorem~\ref{thm:rank-main}
is the following bound.

\begin{corollary}\label{cor:curve-bound}
For a real planar polynomial vector field of degree
$d\ge1$, at most $d(d+1)/2-1$ distinct irreducible
invariant algebraic curves can contain at least one
limit cycle.
\end{corollary}

The same number appears in the closing remark of
\cite[Section~5]{GasullGiacomini23}, but in a different
context: there, a prescribed family of generalized
invariant curves is used to study the number and
stability of limit cycles outside their union, whereas
Corollary~\ref{cor:curve-bound} gives an upper bound
on the number of invariant algebraic curves that
themselves contain limit cycles.

Recall that an \emph{inverse integrating factor} is
a $C^1$ function $V\not\equiv0$ satisfying
$X(V)=V\Div X$. When $V$ is a polynomial, the rational
one-form
$(-Q\,\dd x+P\,\dd y)/V$
is closed on $\{V\ne0\}$. Under suitable assumptions
on the irreducible factors of $V$ over $\C$, this form
admits a single-valued real primitive on each connected
component of $\{V\ne0\}$.
A primitive $H$ satisfies $\dd H=(-Q\,\dd x+P\,\dd y)/V$. Therefore, $X(H)=(-QP+PQ)/V=0$, and so $H$ is constant along solutions.

A key ingredient in the proof of the cofactor-rank
theorem is the following nonexistence criterion for
limit cycles, which is also of independent interest.

\begin{theorem}\label{thm:real-poles}
Assume that $X$ admits a nonzero polynomial inverse
integrating factor $V\in\R[x,y]$. If every irreducible
factor of $V$ over $\C$ is a constant multiple of a
real polynomial, then $X$ has no limit cycles.
\end{theorem}

By \cite[Theorem~9]{GLV96}, every limit cycle must
be contained in the zero set of any inverse integrating
factor defined in a neighborhood of the cycle.
However, under the additional factorization hypothesis of
Theorem~\ref{thm:real-poles} even limit
cycles contained in $V=0$ are excluded.
For quadratic systems, Coll, Ferragut and Llibre
\cite[Theorem~3]{CFL10} proved the stronger conclusion that
the existence of a polynomial inverse integrating factor
excludes limit cycles, regardless of its factorization
over~$\C$. As Example~\ref{ex:quintic} shows,
the restriction on the irreducible factors of $V$ cannot in
general be omitted for polynomial vector fields of higher degree.

A further consequence of the cofactor-rank theorem concerns the time
mean and stability of periodic orbits of quadratic vector
fields. For a periodic solution $\gamma(t)=(x(t),y(t))$
of period $T$ with orbit~$\Gamma$, we define its
\emph{time mean} by
\[
m_\Gamma=\frac1T\int_0^T (x(t),y(t))\,\dd t.
\]
Since the time average of an affine function along $\Gamma$
coincides with its value at $m_\Gamma$, the affine nature of
the cofactors and the divergence in the quadratic case allows
us, under suitable hypotheses, to determine the time mean and
the characteristic exponent per unit time of a periodic orbit
directly from algebraic data, without explicit knowledge of
the orbit itself. Recall that the \emph{characteristic exponent
per unit time} of a periodic orbit $\Gamma$ of least positive period $T$ is
given by
\[
\lambda_\Gamma=\frac1T\log\Pi'(0)
 =\frac1T\int_0^T\Div X(\gamma(t))\,\dd t,
\]
where $\Pi$ is the corresponding Poincaré return map,
with its fixed point at $0$.
The periodic orbit is said to be hyperbolic if $\Pi'(0)\ne1$.

\begin{corollary}
\label{cor:means}
Let $X$ be a real planar polynomial vector field of degree
at most two. Let $F_1,F_2\in\R[x,y]$ be
nonassociate absolutely irreducible invariant polynomials, with cofactors
$K_1,K_2$, respectively. Suppose that $K_1,K_2,\Div X$ are linearly independent.
If the curve $F_i=0$ contains a periodic orbit, then every periodic orbit on this
curve has the same time mean $m_i$, which is the unique solution of the equations
\begin{equation}\label{eq:mean-lines-main}
K_j(m_i)=0,\quad (\Div X-K_i)(m_i)=0,
 \quad \{i,j\}=\{1,2\}.
\end{equation}
Moreover, these periodic orbits are hyperbolic and have the same characteristic
exponent per unit time, namely $\Div X(m_i)=K_i(m_i)\ne0$.
If both curves contain periodic orbits, then $m_1\ne m_2$.
\end{corollary}

The equations determining the time mean also appear in
\cite[proof of Corollary~5.3]{GasullGiacomini23}, under additional
determinant hypotheses. Theorem~\ref{thm:rank-main}
establishes the linear independence of the cofactors and the
divergence whenever both curves contain limit cycles, regardless
of the degree of the vector field.
For a quadratic field, Corollary~\ref{cor:means} requires only this linear independence
and the existence of a periodic orbit on the curve under
consideration. Its proof is given at the end of
Section~\ref{sec:rank-obstruction}.

We next investigate the implications of the cofactor-rank theorem for
the uniqueness of algebraic limit cycles of \emph{quadratic} vector
fields. Although Corollary~\ref{cor:curve-bound} allows for
two distinct irreducible invariant algebraic curves containing
limit cycles, the particular geometry of quadratic systems,
combined with the cofactor-rank theorem, gives stronger
restrictions on the possible configurations of these cycles.

We now consider systems of the form
\begin{equation*}
 \dot x=P(x,y),\quad \dot y=Q(x,y),\quad
 P,Q\in\R[x,y],\quad \max\{\deg P,\deg Q\}=2.
\end{equation*}

For quadratic vector fields, the cofactors are affine
polynomials, a fact that is particularly useful in addressing
the classical conjecture that a real planar quadratic
polynomial vector field has at most one algebraic limit
cycle \cite{LV17,LV18}. While Hilbert's sixteenth problem concerns
all limit cycles, this conjecture focuses specifically on
those contained in invariant algebraic curves.
For a recent survey of algebraic limit cycles and related
open problems, we refer to \cite{Llibre25}.

Several partial results in support of the conjecture are
known. In particular, if a quadratic system admits an
algebraic limit cycle of degree two or four, then this is
its only limit cycle, algebraic or otherwise~\cite{CGL01} (the degree of an algebraic limit cycle is the degree of
the uniquely determined irreducible invariant algebraic
curve containing it; see Lemma~\ref{lem:abs-irr}).
Moreover, all families of quadratic systems admitting
algebraic limit cycles of degree four have been classified
in~\cite{CLS04}, while algebraic limit cycles of degree
three do not exist; see \cite{LV17,LV18}.
Examples of algebraic limit cycles of degrees five and six
were constructed in~\cite{CLS05}, and an additional family
of degree five was obtained by means of quadratic plane
Cremona maps in~\cite{AFL21}.
These results highlight the importance of developing
methods to establish uniqueness without any a priori
restriction on the degree of the invariant algebraic curve.

Further uniqueness results for quadratic systems with three
real projective equilibrium directions at infinity were
established in~\cite{LV18} under suitable nonresonance
conditions, while restrictions involving finite equilibria
were obtained in~\cite{LZ19}. The possible nested
configurations of limit cycles in quadratic systems are
discussed in a broader setting in~\cite{Zegeling24}.
Beyond the quadratic case, we refer the reader to
\cite{GasullGiacomini23} for results on the number of limit
cycles in the presence of invariant algebraic curves, and
to \cite{GasullSantana26} for constructions of polynomial
vector fields of arbitrary degree with prescribed invariant
algebraic curves.

To describe the possible configurations of two distinct
algebraic limit cycles, we distinguish between their relative
position and the invariant algebraic curves containing
them.
Two distinct algebraic limit cycles may be
\emph{nested}, with one lying in the bounded interior
of the other, or \emph{nonnested}, with disjoint
interiors. In either case, they may be ovals
of the same irreducible invariant algebraic curve or
of distinct such curves (by an \emph{oval} of a real
algebraic curve we mean a compact connected component
of its real zero set that is nonsingular and homeomorphic
to a circle).
Chavarriga, Garc\'{\i}a and Sorolla ruled out one of these
four configurations by proving that two algebraic limit
cycles lying on distinct irreducible invariant algebraic
curves cannot be nonnested \cite[Theorem~1]{CGS06}.
Their result does not address the nested configuration
on distinct curves or either of the two configurations
involving ovals of a common irreducible invariant
algebraic curve.

Cao and Llibre recently ruled out the existence of two
nested algebraic limit cycles on distinct irreducible
invariant algebraic curves and established the corresponding
rank and time-mean results for quadratic systems~\cite{CaoLlibre}.
We provide an independent proof of their nonexistence result
as an application of our general cofactor-rank theorem
(Theorem~\ref{thm:rank-main}). Our approach combines an
analysis of the finite equilibria with an analysis of the
equilibria at infinity. The former relies on a cofactor
inequality at a node (Lemma~\ref{lem:nodeineq}) and a weighted
divergence criterion on the region enclosed by a periodic
orbit (Lemma~\ref{lem:weighted-dulac}). For the latter, we
establish a formula for the leading homogeneous part of
the cofactor at a common projective zero of the highest-degree
homogeneous parts of the components of the vector field.
This formula is valid in arbitrary degree
(Proposition~\ref{prop:infty-cofactor}).
Combined with Corollary~\ref{cor:means}, it allows us to
exclude such common projective zeros in the quadratic
configuration under consideration.
Combining the restrictions obtained at finite equilibria
and at infinity, we establish the following result.

\begin{theorem}
\label{thm:main}
A real planar quadratic polynomial vector field does not admit
two nested algebraic limit cycles contained in distinct
irreducible invariant algebraic curves.
\end{theorem}

Combining Theorem~\ref{thm:main} with
\cite[Theorem~1]{CGS06}, we conclude that any two distinct
algebraic limit cycles of a quadratic vector field, if they
exist, must be ovals of the same irreducible invariant
algebraic curve.
We therefore turn to the configurations of limit cycles
on a common irreducible invariant algebraic curve.
The cofactor-rank theorem, even in the case of a single
invariant curve, provides a further obstruction that
allows us to rule out the nonnested configuration.
More precisely, we establish the following result.

\begin{theorem}
\label{thm:same-curve}
A real planar quadratic polynomial vector field does not admit two
nonnested algebraic limit cycles contained in the same irreducible
invariant algebraic curve.
\end{theorem}

As in Theorem~\ref{thm:main}, the result holds without any
restriction on the degree of the invariant algebraic curve
or any assumption on the hyperbolicity of the limit cycles.
Together with \cite[Theorem~1]{CGS06}, these two theorems
reduce the classical uniqueness conjecture to a single
remaining configuration, as stated in the following
corollary.

\begin{corollary}
Any two distinct algebraic limit cycles of a real planar
quadratic polynomial vector field, if they exist, are
nested and lie on the same irreducible invariant
algebraic curve.
\end{corollary}

The uniqueness conjecture is thus reduced to determining
whether two nested ovals of the same irreducible invariant
algebraic curve can both be limit cycles of a quadratic
vector field. Such a curve must have degree at least five,
since the existence of an algebraic limit cycle of degree
two or four precludes the existence of any other limit
cycle \cite{CGL01}, and algebraic limit cycles of degree
three do not exist.

The proof of Theorem~\ref{thm:same-curve} relies on the
linear independence of the cofactor $K$ and the divergence,
established in Theorem~\ref{thm:rank-main} for $k=1$.
Using the weighted integral identity in
Lemma~\ref{lem:weighted-dulac}, we show that the zero line
of $\Div X+(s-1)K$ intersects the bounded interiors of both
limit cycles for every $s>0$. In suitable coordinates adapted
to the two enclosed equilibria, this implies that the
coefficients of $x$ in $K$ and $\Div X-K$ have the same sign.
The saddle obstruction and the signs at a real equilibrium
direction at infinity then show that both coefficients are positive. The resulting
restrictions at infinity imply that the projective closure
of the invariant curve intersects the line at infinity
at a single point, where the curve has multiplicity at least
$n-2$, with $n$ denoting its degree. Finally, applying
B\'ezout's theorem to the line joining this point
to an enclosed equilibrium lying on the invariant curve
yields the desired contradiction.

The paper is organized as follows.
Section~\ref{sec:prelim} establishes preliminary results
on invariant algebraic curves and time averages along
periodic orbits that will be used throughout the paper.
Section~\ref{sec:rank-obstruction} contains the proof of the
cofactor-rank theorem and the nonexistence criterion for
limit cycles in the presence of polynomial inverse
integrating factors. We first establish the cofactor-rank theorem
for two invariant curves and then extend the argument
to an arbitrary finite family. We also derive its
corollaries and give an example illustrating the necessity
of the factorization hypothesis in
Theorem~\ref{thm:real-poles}.
Section~\ref{sec:proof-architecture} establishes
Theorem~\ref{thm:main} by combining the cofactor-rank theorem
with a detailed study of finite equilibria and equilibria
at infinity. The restrictions obtained in these two settings
are shown to be incompatible by means of B\'ezout's theorem.
Finally, Section~\ref{sec:same-curve} establishes
Theorem~\ref{thm:same-curve}. The proof combines the
cofactor-rank theorem with a weighted divergence identity
and the geometry of the two disjoint regions enclosed by
the limit cycles to obtain a lower bound on the multiplicity
of the common invariant algebraic curve at infinity.
Applying B\'ezout's theorem then yields a contradiction.

\section{Preliminaries}\label{sec:prelim}

Throughout the paper, we denote by $K_f$ the cofactor of
an invariant algebraic curve $f=0$, as defined in
\eqref{eq:cofactor-def}, and by $\Div X=P_x+Q_y$ the
divergence of the vector field $X$.
All periodic orbits are understood to be nonconstant.
We write $\N_0=\N\cup\{0\}$ and $\Q^+=\{r\in\Q:r>0\}$.
When a curve $f=0$ is called irreducible, $f$~denotes an
irreducible defining polynomial, without repeated factors.
Given a periodic orbit $\Gamma$, we denote by $\Delta$
the bounded connected component of $\R^2\setminus\Gamma$,
so that $\partial\Delta=\Gamma$ and
$\overline\Delta=\Delta\cup\Gamma$.

When considering two periodic orbits $\Gamma_f$ and
$\Gamma_g$, we denote their bounded interiors by
$\Delta_f$ and $\Delta_g$, respectively.

\subsection{Invariant supports and periodic ovals}

The following properties of invariant algebraic curves
will be used throughout the paper. In particular, the
rank argument uses them to choose a transverse coordinate
along a periodic orbit on one invariant curve while the
defining polynomials of the other curves remain nonzero,
even if the original polynomial defining the curve
containing the orbit is reducible or has repeated factors.

\begin{lemma}
\label{lem:abs-irr}
Let $F\in\R[x,y]$ be a nonconstant polynomial defining
an invariant algebraic curve of $X$. If its real zero set
contains a periodic orbit~$\Gamma$, then $F$ has a real irreducible
factor whose zero set contains that orbit. This factor is
irreducible over $\C$.
The zero sets of two nonassociate irreducible invariant
polynomials cannot intersect at a point of a periodic
orbit. Moreover, every real algebraic singularity of a
reduced invariant algebraic curve is an equilibrium of
the vector field.
\end{lemma}

\begin{proof}
Take $p\in\Gamma$ and let $f$ be a real irreducible factor
of $F$ with $f(p)=0$. Write $F=f^m H$, where $f\nmid H$. The
product rule gives
\[
 mH X(f)=f\bigl(K_FH-X(H)\bigr).
\]
Thus $f$ divides $X(f)$, since $f$ is prime and does not
divide $mH$.
Along the solution $\gamma$ through $p$ the function
$f\circ\gamma$ satisfies the equation
$(f\circ\gamma)'=(K_f\circ\gamma)(f\circ\gamma)$ with zero
initial value. Hence $f$ vanishes on all of $\Gamma$.

If $f$ were reducible over $\C$, then its irreducibility
over $\R$ would imply that $f=c h\bar h$ for two nonassociate
conjugate irreducible factors $h,\bar h\in\C[x,y]$ and a
real constant $c\ne0$. Indeed, a complex irreducible factor
associated with its conjugate can be multiplied by a
nonzero constant to obtain a polynomial with real
coefficients, while a nonassociate conjugate pair gives
the real divisor $h\bar h$. All real zeros of $f$ would
then be common zeros of $h$ and $\bar h$. B\'ezout's
theorem implies that this set of common zeros is finite,
whereas $\Gamma$ has infinitely many points.
Similarly, an invariant curve defined by a real
irreducible polynomial nonassociate to $f$ cannot intersect
$\Gamma$: by invariance, it would contain the whole orbit,
and hence its defining polynomial would also be absolutely
irreducible, contradicting B\'ezout's theorem.

The last assertion of the lemma is recalled for real
curves in~\cite[Section~1]{GG}. For completeness, we prove
it over $\C$. At a regular point $p$ of $X$, take local
holomorphic coordinates $(z,w)$ centered at $p$ in which
$X=\partial_z$.
For a reduced invariant equation $h=0$, the cofactor
equation gives
$
 h(z,w)=A(z,w)h(0,w),
$
where $A$ is a nonvanishing holomorphic function.
If $p$ lies on the curve, then $h(0,w)$ must have a simple
zero at $w=0$: a multiple zero would make every point
of the local orbit $w=0$ singular, whereas, by B\'ezout's
theorem, a reduced algebraic plane curve has only finitely
many singular points. Thus the curve is nonsingular at
$p$.
\end{proof}

\subsection{Time averages and cofactors}

The following properties follow from periodicity and positivity.
They will be used in the proof of the cofactor-rank theorem
and in the study of finite equilibria.
Let $\Gamma$ be a periodic orbit of period $T>0$,
parameterized by a solution $\gamma(t)=(x(t),y(t))$,
$0\le t\le T$. For a continuous function $F$ on $\Gamma$, set
\begin{equation*}
 \av{F}_\Gamma:=\frac1T\int_0^T F(\gamma(t))\,\dd t.
\end{equation*}

\begin{lemma}\label{lem:avg-rules}
Let $\Gamma$ be a periodic orbit of period $T>0$.
Then the following properties hold:
\begin{enumerate}[label=(\roman*)]
\item For $a,b\in\R$ and continuous
$F,G$ on $\Gamma$,
$
 \av{aF+bG}_\Gamma
 =a\av F_\Gamma+b\av G_\Gamma.
$
\item If $H$ is $C^1$ on a
neighborhood of $\Gamma$, then $\av{X(H)}_\Gamma=0.$
\item If $F$ is continuous, nonnegative
and not identically zero on $\Gamma$, then
\begin{equation}\label{eq:avg-pos}
 \av F_\Gamma>0.
\end{equation}
\end{enumerate}
\end{lemma}

\begin{proof}
Property~(i) follows from the linearity of integration.
For~(ii), the chain rule and periodicity give
\[
T\av{X(H)}_\Gamma=H(\gamma(T))-H(\gamma(0))=0.
\]
Finally, for~(iii), continuity gives an interval of
positive length on which $F\circ\gamma$ is bounded below
by a positive constant, while $F\ge0$ on the rest of
the orbit.
\end{proof}

If $h$ is an invariant polynomial with cofactor $K_h$
and $h$ does not vanish along $\Gamma$, then $\log|h|$
is a well-defined $C^1$ function
in a neighborhood of $\Gamma$. Hence,
\begin{equation}\label{eq:foreign-cofactor}
 \av{K_h}_\Gamma=\av{X(\log|h|)}_\Gamma=0.
\end{equation}
This argument \emph{cannot} be applied to the cofactor
of an invariant algebraic curve containing $\Gamma$,
since its defining polynomial vanishes identically
on $\Gamma$.
Another useful consequence of~\eqref{eq:avg-pos} is that
if $U$ is continuous and positive on $\Gamma$ and $y$
is not identically zero on $\Gamma$, then
$\av{y^2/U}_\Gamma>0$.
This inequality will be used repeatedly below.

The following identities combine the cofactor-divergence
formula of \cite[Theorem~2]{GG} with the time-average
identities established above.

\begin{lemma}
\label{lem:cofactor-avg}
Let $\Gamma_f$ be a periodic orbit on the real irreducible
invariant algebraic curve $f=0$. Then
$
 \av{K_f}_{\Gamma_f}=\av{\Div X}_{\Gamma_f}.
$
If $g=0$ is a distinct irreducible invariant algebraic
curve (not necessarily containing a periodic orbit), then we
also have
\[
 \av{K_g}_{\Gamma_f}=0,\quad
 \av{D}_{\Gamma_f}=0,\quad D=K_f+K_g-\Div X.
\]
\end{lemma}

\begin{proof}
By Lemma~\ref{lem:abs-irr}, $\nabla f$ is nonzero along
$\Gamma_f$, and so the cofactor-divergence formula
\cite[Theorem~2]{GG} gives the first identity.
Equivalently, one can see this from the
Poincar\'e multiplier. Since $f$ is a transverse
coordinate near $\Gamma_f$, the invariance identity
$X(f)=K_ff$ gives the transverse multiplier
$\exp(\int_0^T K_f(\gamma(t))\,\dd t)$, where $T$ is the least positive period of $\Gamma_f$ and
$\gamma$ is a solution parametrizing this orbit.
Indeed, take a transversal $\sigma(s)$ with $f(\sigma(s))=s$,
and let $\gamma_s(t)$ be the solution through $\sigma(s)$
with first-return time $T(s)$. Integrating $\dot f=K_ff$ gives
\[
 \Pi(s)=s\exp\biggl(\int_0^{T(s)}K_f(\gamma_s(t))\,\dd t\biggr).
\]
Since $T(s)\to T$ and the solutions depend continuously on $s$,
the quotient $\Pi(s)/s$ tends to the required multiplier.
On the other hand, Liouville's formula gives the same multiplier as
$\exp(\int_0^T\Div X(\gamma(t))\,\dd t)$.
Indeed, $v(t)=X(\gamma(t))$ is a nonzero periodic solution of the
variational equation $\dot v=DX(\gamma(t))v$, and so the multiplier in the tangent direction is~$1$. Liouville's formula gives the determinant of the variational
map after time~$T$, and so the remaining transverse multiplier must
be equal to that determinant.
The two former integrals are real, and so the equality of their
exponentials yields the asserted equality of averages.
Since $f=0$ and $g=0$ are distinct irreducible invariant
algebraic curves, Lemma~\ref{lem:abs-irr} implies that
$g$ does not vanish along $\Gamma_f$.
Hence, by~\eqref{eq:foreign-cofactor}, we have
$\av{K_g}_{\Gamma_f}=0$, and the definition of $D$ yields
$\av D_{\Gamma_f}=0$.
\end{proof}

\section{The cofactor-rank theorem}\label{sec:rank-obstruction}

We begin by establishing the linear independence asserted
in Theorem~\ref{thm:rank-main} for two invariant algebraic
curves. This case allows us to present separately the two
main ingredients of the proof: the local restrictions
imposed by the Poincar\'e return map near each limit cycle
and the global obstruction obtained from a closed rational
one-form. We then extend the argument to an arbitrary
finite family of invariant algebraic curves.

Related arguments involving cofactors and inverse
integrating factors were used in
\cite[Propositions~14 and~15]{CGS06} in the study of
nonnested algebraic limit cycles of quadratic systems.
Our approach establishes a more general linear independence
result, valid for planar polynomial vector fields of
arbitrary degree, regardless of the relative positions
of the limit cycles.

\begin{lemma}
\label{lem:rank}
Suppose that two distinct real absolutely irreducible invariant
algebraic curves $f=0$ and $g=0$ of a planar polynomial vector
field $X$ each contain a limit cycle.
Then $K_f,K_g,\Div X$ are linearly independent over $\R$.
In particular, neither cofactor is constant.
\end{lemma}

We first establish some auxiliary results needed in the
proof of Lemma~\ref{lem:rank}.

\subsection{Closed rational one-forms}

The following lemma gives a decomposition of closed rational
one-forms. We use its real affine version to obtain a
single-valued primitive on each connected component of the
complement of the poles in the real plane.

\begin{lemma}\label{lem:rational-decomp}
Let $h_1,\ldots,h_r\in\R[x,y]$, with $r\ge0$, be pairwise
nonassociate, absolutely irreducible polynomials. If a
closed rational one-form $\omega$ has the form
\[
 \omega=\frac{U\,\dd x+W\,\dd y}{\prod_{j=1}^r h_j^{n_j}},
 \quad U,W\in\R[x,y],\quad n_j\in\mathbb N,
\]
then there exist $c_1,\ldots,c_r\in\R$ and $R\in\R(x,y)$
such that
\[
 \omega=\dd R+\sum_{j=1}^r c_j\frac{\dd h_j}{h_j}
\]
(with the convention that the product is $1$ for $r=0$).
Moreover, all finite poles of $R$ lie on $\prod_j h_j=0$.
In particular, for $r=0$ the primitive $R$ is polynomial.
\end{lemma}

The lemma follows from the integration formula for closed
rational one-forms on the projective plane given in
\cite[Example~1.6, p.~174]{Scardua97}, which ensures that
the poles of the rational part of the primitive are contained
in the polar divisor of the one-form. Passing to the affine
chart, in which the homogeneous coordinate defining the
line at infinity is set equal to~$1$, leaves only the
finite factors $h_1,\ldots,h_r$. Since $\omega$ and each
$h_j$ have real coefficients, one can replace $R$ and $c_j$
in the complex decomposition by their real parts
$(R+\overline R)/2$ and $(c_j+\overline c_j)/2$,
respectively. This yields the desired real decomposition
without introducing additional poles.
On any connected region where the $h_j$ are nonzero, we have
$\dd\log|h_j|=\dd h_j/h_j$. Thus the primitive is
$R+\sum_j c_j\log|h_j|$, with real logarithms.
For an alternative derivation of the complex integration
formula based on partial fractions, see
\cite[Section~2]{Christopher}.

\subsection{Auxiliary cofactor lemmas and the proof of the rank lemma}

The following lemma gives a criterion for showing that
a periodic orbit is not isolated, based on the existence
of a first integral in a one-sided neighborhood of the orbit.
We use this criterion in the proof of
Lemma~\ref{lem:cofactor-independence}. A related argument
was used in~\cite[proof of Theorem~2.1]{GasullGiacomini23}
to study limit cycles lying outside invariant algebraic curves.

\begin{lemma}
\label{lem:integral-test}
Let $\Gamma$ be a periodic orbit of a real
analytic planar vector field $X$, and let
$\sigma\colon(-\delta,\delta)\to\R^2$ be an analytic
transversal with $\sigma(0)\in\Gamma$.
Suppose that a real-valued $C^1$ function $H$ is
defined on an open set containing the trajectory
segments from $\sigma(s)$ to their first return
to the transversal, for all sufficiently small $s>0$.
If $X(H)=0$ on this set and $H\circ\sigma$ is
strictly monotone for sufficiently small $s>0$,
then $\Gamma$ is not a limit cycle.
\end{lemma}

\begin{proof}
Let $\Pi$ be the first-return map in the coordinate $s$.
Since $H$ is constant along each trajectory segment
joining $\sigma(s)$ to $\sigma(\Pi(s))$, we have
$
 H(\sigma(\Pi(s)))=H(\sigma(s)).
$
Since $\Pi(0)=0$ and $\Pi'(0)>0$, both $s$ and $\Pi(s)$
belong to the interval of strict monotonicity of
$H\circ\sigma$ for all sufficiently small $s>0$.
Thus $\Pi(s)=s$ for all sufficiently small $s>0$,
which gives periodic orbits arbitrarily close to $\Gamma$.
\end{proof}

An argument based on the proportionality of cofactors
was used in~\cite[proof of Theorem~1.3]{GasullGiacomini23}
to exclude limit cycles lying outside the invariant
algebraic curves. In contrast, the following lemma
establishes the linear independence of the cofactors
when each of the two invariant curves contains a limit
cycle.

\begin{lemma}
\label{lem:cofactor-independence}
Let $X=P\partial_x+Q\partial_y$ be a real planar polynomial
vector field. Suppose that $f,g\in\R[x,y]$ define distinct
absolutely irreducible invariant algebraic curves, with
cofactors $K_f,K_g$, containing limit cycles
$\Gamma_f$ and $\Gamma_g$, respectively.
Then $K_f,K_g$ are linearly independent over $\R$ and neither
is constant.
\end{lemma}

\begin{proof}
By Lemma~\ref{lem:abs-irr}, $g$ does not vanish on
$\Gamma_f$, and $f$ does not vanish on $\Gamma_g$.

Suppose first that $K_f=0$. Then $f$ is a first integral.
Since $\nabla f\ne0$ along $\Gamma_f$, its restriction to a
sufficiently small transversal is strictly monotone.
Hence, by Lemma~\ref{lem:integral-test}, $\Gamma_f$ is not
isolated, a contradiction. By symmetry, we conclude that
$K_f\ne0$ and $K_g\ne0$.

Suppose now that $K_f=\lambda K_g$ for some $\lambda\in\R$.
Choose a sufficiently small annular neighborhood of
$\Gamma_f$ in which $g$ does not vanish and $f$ vanishes
only on $\Gamma_f$.
Such a neighborhood exists because $g$ is nonzero and
$\nabla f\ne0$ on the compact orbit. The implicit function theorem
identifies $f=0$ locally with the orbit.
On one side of~$\Gamma_f$, set
\[
 H=\log|f|-\lambda\log|g|.
\]
By the defining identities for $K_f$ and
$K_g$, we obtain $X(H)=K_f-\lambda K_g=0$.
Now choose an analytic transversal $\sigma(s)$ through
$p\in\Gamma_f$, parametrized by $f(\sigma(s))=s$.
For sufficiently small $s>0$, since $g(p)\ne0$, we have
\[
 \frac{\dd}{\dd s}H(\sigma(s))
=\frac1s-\lambda\frac{\dd}{\dd s}
          \log|g(\sigma(s))|
=\frac1s-\lambda
   \frac{\nabla g(\sigma(s))\cdot\sigma'(s)}
        {g(\sigma(s))}
        =\frac1s+O(1).
\]
Thus $H\circ\sigma$ is strictly monotone for sufficiently
small $s>0$.
By Lemma~\ref{lem:integral-test}, $\Gamma_f$ is not isolated,
again a contradiction. Hence $K_f$ and $K_g$ are linearly
independent.

Finally, if $K_f\equiv\kappa$ is constant, then, since
$f$ does not vanish on $\Gamma_g$,
identity~\eqref{eq:foreign-cofactor} gives
$\av{K_f}_{\Gamma_g}=0$. Thus $\kappa=0$, contradicting
the fact that $K_f\ne0$.
Interchanging $f$ and $g$ proves that $K_g$ cannot be constant.
\end{proof}

The following lemma recalls a classical argument from
Darboux theory, showing how a linear relation between
the cofactors and the divergence gives rise to a closed
one-form; see \cite[proof of Theorem~1.3]{GasullGiacomini23}
and \cite[Section~2]{GGG}.

\begin{lemma}
\label{lem:cofactor-closed}
Let $f,g$ be invariant real polynomials with cofactors
$K_f,K_g$.
If $\Div X=aK_f+bK_g$ for some constants $a,b\in\R$,
then on every connected component of $\{fg\ne0\}$ the
form
\[
 \omega_{a,b}=\frac{-Q\,\dd x+P\,\dd y}
 {|f|^a|g|^b}
\]
is closed and satisfies $\omega_{a,b}(X)=0$.
\end{lemma}

\begin{proof}
On each connected component of $\{fg\ne0\}$, define
$V=|f|^a|g|^b$. By the defining identities for the
cofactors, we obtain
\[
 \frac{X(V)}{V}=aK_f+bK_g=\Div X.
\]
Since the numerator of $\omega_{a,b}$ annihilates $X$,
we have $\omega_{a,b}(X)=0$. Moreover,
\[
 \dd\omega_{a,b}
 =\frac{V\Div X-X(V)}{V^2}\,\dd x\wedge\dd y=0,
\]
which gives the desired result.
\end{proof}

Now we establish two results that will be used
in the proof of Lemma~\ref{lem:cofactor-exponents}.
The first describes how a closed one-form that annihilates
the vector field induces an invariance identity for the
Poincar\'e return map; see also \cite[Section~2]{GGG}.

\begin{lemma}
\label{lem:closed-return}
Let $\Gamma$ be a periodic orbit and let $\Sigma$ be a
transversal parametrized by $\sigma(s)$, with return map
$\Pi(s)$.
Suppose that a $C^1$ one-form $\omega$ is defined on a
one-sided open neighborhood containing the trajectory
segments from $\sigma(s)$ to their first return to
$\Sigma$, for all sufficiently small $s$ on that side,
and satisfies $\dd\omega=0$ and $\omega(X)=0$.
Writing $\sigma^*\omega=w(s)\,\dd s$, we have
\begin{equation}\label{eq:return-abstract}
 w(\Pi(s))\Pi'(s)=w(s)
\end{equation}
for all sufficiently small $s$ on that side.
\end{lemma}

\begin{proof}
Let $\Phi_t$ be the flow of $X$, and set
$z(s,t)=\Phi_t(\sigma(s))$. Since $z_t=X(z)$ and
$\omega(X)=0$, the pullback of $\omega$ has the form
\[
 z^*\omega=\beta(s,t)\,\dd s,
 \quad \beta(s,t)=\omega_{z(s,t)}(z_s(s,t)).
\]
Since $\dd\omega=0$, we obtain
\[
 0=\dd(z^*\omega)
 =\frac{\partial\beta}{\partial t}\,\dd t\wedge\dd s.
\]
Thus $\beta(s,t)$ is independent of $t$, and hence
$\beta(s,t)=\beta(s,0)=w(s)$.

Let $T(s)$ be the first-return time. Differentiating
the identity $z(s,T(s))=\sigma(\Pi(s))$ with respect
to $s$, we obtain
\[
 z_s(s,T(s))+X(z(s,T(s)))T'(s)
 =\sigma'(\Pi(s))\Pi'(s).
\]
Applying $\omega$ to both sides and using
$\omega(X)=0$ yields
\[
 \omega_{z(s,T(s))}(z_s(s,T(s)))
 =\Pi'(s)\omega_{\sigma(\Pi(s))}(\sigma'(\Pi(s))).
\]
By the definitions of $\beta$ and $w$, this gives
\[
 w(\Pi(s))\Pi'(s)=\beta(s,T(s))=\beta(s,0)=w(s),
\]
which establishes~\eqref{eq:return-abstract}.
\end{proof}

For analytic inverse integrating factors, the relationship
between their order of vanishing along a limit cycle and
the multiplicity of the cycle was established in
\cite[Theorem~3 and Corollary~4]{GGG}.
The following lemma gives a corresponding result for
densities defined on one side of the periodic orbit,
allowing for arbitrary real exponents.

\begin{lemma}
\label{lem:density-exponent}
Let $\Pi$ be the analytic return map of an isolated periodic
orbit, expressed in a coordinate $s\ge0$ with $\Pi(0)=0$ and
$\mu=\Pi'(0)>0$. Suppose that, for sufficiently small $s>0$,
\[
 w(s)=s^{-a}\chi(s),\quad a\in\R,
\]
where $\chi$ is real-valued and continuous near $0$,
$\chi(0)\ne0$ and $w(\Pi(s))\Pi'(s)=w(s)$. Then
\[
 a=\begin{cases}
 1,&\mu\ne1,\\
 m,&\mu=1,
 \end{cases}
\]
where, in the second case,
$\Pi(s)=s+cs^m+O(s^{m+1})$ for some integer $m\ge2$ and $c\ne0$.
\end{lemma}

\begin{proof}
Since the orbit is isolated, the analytic displacement
$\Pi(s)-s$ cannot vanish identically in a neighborhood
of $s=0$. Hence this displacement has a first nonzero
term $cs^m$, with $c\ne0$. Its order is $m=1$ if
$\mu\ne1$ and $m\ge2$ if $\mu=1$.
Consider the integral
\[
 I(s)=\int_s^{\Pi(s)}w(u)\,\dd u.
\]
For each $s>0$, both endpoints are positive, and
so the integral stays away from the possible singularity at
$u=0$.
By hypothesis, its derivative is
\[
 I'(s)=w(\Pi(s))\Pi'(s)-w(s)=0.
\]
For sufficiently small $s>0$, the displacement is
nonzero and $w$ has constant sign, and so $|I(s)|$ is a
positive constant.
Since $\Pi(s)/s\to\mu>0$ as $s\to0^+$, there exist
$C_1,C_2>0$ such that
$
 C_1\leq u/s\leq C_2
$
for all sufficiently small $s>0$ and every $u$ between
$s$ and $\Pi(s)$. Therefore,
$u^{-a}/s^{-a}=(u/s)^{-a}$ is bounded above and below
by positive constants independent of $s$ and $u$.
Moreover, both $s$ and $\Pi(s)$ tend to zero as $s\to0^+$.
By the continuity of $\chi$ and the fact that $\chi(0)\ne0$,
the function $|\chi(u)|$ is also bounded above and below
by positive constants independent of $s$ and $u$ on the
interval between $s$ and $\Pi(s)$.
Since $w(u)=u^{-a}\chi(u)$, there exist $C_3,C_4>0$
such that
\[
 C_3s^{-a}\leq |w(u)|\leq C_4s^{-a}.
\]
As $w$ has constant sign on this interval, integration gives
\[
 C_3s^{-a}|\Pi(s)-s|
 \leq |I(s)|
 \leq C_4s^{-a}|\Pi(s)-s|.
\]
On the other hand, since
\[
 \Pi(s)-s=cs^m+O(s^{m+1}),\quad c\ne0,
\]
there exist $C_5,C_6>0$ such that
\[
 C_5s^{m-a}\leq |I(s)|\leq C_6s^{m-a}
\]
for all sufficiently small $s>0$.
If $m>a$, the upper bound implies that $|I(s)|\to0$
as $s\to0^+$, whereas if $m<a$, the lower bound implies
that $|I(s)|\to+\infty$.
Since $|I(s)|$ is a positive constant, we conclude that $a=m$.
\end{proof}

Combining the return-map identities established in
Lemmas~\ref{lem:closed-return} and~\ref{lem:density-exponent}
with Lemma~\ref{lem:cofactor-closed}, we now show that
the existence of a limit cycle on each of the two invariant
algebraic curves imposes restrictions on the coefficients
of a linear relation between their cofactors and the divergence.
For quadratic vector fields, Cao and Llibre established
the positivity and integrality of these coefficients
using a related one-sided return-map argument
\cite[Lemma~2.2]{CaoLlibre}.
Our result extends this conclusion to planar polynomial
vector fields of arbitrary degree.

\begin{lemma}
\label{lem:cofactor-exponents}
Let $f,g\in\R[x,y]$ be nonassociate absolutely irreducible
invariant polynomials whose zero sets contain limit cycles
$\Gamma_f$ and $\Gamma_g$, respectively.
Suppose that $\Div X=aK_f+bK_g$ for some real constants
$a,b$. Then
\begin{equation}\label{eq:ab-integers}
 a,b\in\N.
\end{equation}
More precisely, each exponent is $1$ when the corresponding
return multiplier differs from $1$, and otherwise coincides
with the order of the first nonzero term of the corresponding
displacement map $\Pi(s)-s$.
\end{lemma}

\begin{proof}
We first consider the limit cycle $\Gamma_f$.
By Lemma~\ref{lem:abs-irr}, $g$ does not vanish on
$\Gamma_f$. Choose a real analytic transversal $\sigma(s)$
through $p\in\Gamma_f$, parametrized by $f(\sigma(s))=s$,
and denote its return map by $\Pi_f$.
By Lemma~\ref{lem:cofactor-closed}, the one-form $\omega_{a,b}$
is closed and annihilates $X$ in a sufficiently small
one-sided annular neighborhood of $\Gamma_f$ corresponding
to $s>0$. Its pullback to the transversal is
\[
 \sigma^*\omega_{a,b}=s^{-a}\chi_f(s)\,\dd s,
 \quad
 \chi_f(s)=
 \frac{-Q(\sigma(s))x'(s)+P(\sigma(s))y'(s)}
 {|g(\sigma(s))|^b}
\]
with $\sigma(s)=(x(s),y(s))$. The denominator is nonzero near $s=0$ because $g(p)\ne0$.
The numerator is nonzero at $s=0$ because it is the
determinant of the vectors $X(p)$ and $\sigma'(0)$,
which are linearly independent by transversality.
Thus $\chi_f$ is analytic near $0$ and $\chi_f(0)\ne0$.
By Lemma~\ref{lem:closed-return}, we have
\begin{equation*}
 \Pi_f(s)^{-a}\chi_f(\Pi_f(s))\Pi_f'(s)
   =s^{-a}\chi_f(s).
\end{equation*}
Applying Lemma~\ref{lem:density-exponent} to this identity
gives $a=1$ if $\Pi_f'(0)\ne1$, and $a=m\ge2$ if
$\Pi_f(s)=s+cs^m+O(s^{m+1})$ with $c\ne0$.
In particular, $a\in\N$.
Interchanging $f$ and $g$ and taking a transversal
to $\Gamma_g$ parametrized by $g(\sigma(s))=s$,
we obtain the corresponding assertion for $b$,
thus establishing~\eqref{eq:ab-integers}.
\end{proof}

We now combine the decomposition of closed rational
one-forms established in Lemma~\ref{lem:rational-decomp}
with the criterion for the nonexistence of isolated
periodic orbits based on first integrals. The restriction
on the poles of the rational part of the decomposition
ensures that the resulting first integral is well defined
and single-valued in a sufficiently small one-sided
neighborhood of the periodic orbit.

\begin{lemma}
\label{lem:rational-isolation}
Let $f,g\in\R[x,y]$ be nonassociate absolutely irreducible
invariant polynomials with cofactors $K_f,K_g$.
Suppose that $f=0$ contains a periodic orbit $\Gamma_f$ and that
$\Div X=aK_f+bK_g$ for some positive integers $a,b$. Then
$\Gamma_f$ is not a limit cycle.
\end{lemma}

\begin{proof}
By Lemma~\ref{lem:abs-irr}, we have $\nabla f\ne0$
and $g\ne0$ along $\Gamma_f$.
Since $a,b$ are positive integers, the one-form
\[
 \omega=\frac{-Q\,\dd x+P\,\dd y}{f^ag^b}
\]
is rational (since $a,b$ are positive integers, $f^ag^b$ is a
polynomial). On each connected component of
$\{fg\ne0\}$, the polynomials $f$ and $g$ have constant
signs, and hence
\[
 \omega=(\operatorname{sgn}f)^a
        (\operatorname{sgn}g)^b\,\omega_{a,b},
\]
where $\omega_{a,b}$ is the one-form introduced in
Lemma~\ref{lem:cofactor-closed}.
It follows from that lemma that
$\dd\omega=0$ and $\omega(X)=0$.

By Lemma~\ref{lem:rational-decomp}, there exist
$R\in\R(x,y)$ and real constants $c_f,c_g$ such that
\[
 \omega=\dd R+c_f\frac{\dd f}{f}+c_g\frac{\dd g}{g},
\]
with all finite poles of $R$ contained in $\{fg=0\}$.
Choose a sufficiently small one-sided annular neighborhood
$\mathcal A$ of $\Gamma_f$ contained in $\{fg\ne0\}$,
on the side where $f>0$, and containing the trajectory
segments from a small one-sided transversal to their
first return.
Since all finite poles of $R$ are contained in $\{fg=0\}$,
the function
\[
 H=R+c_f\log|f|+c_g\log|g|
\]
is well defined, real-valued and single-valued on
$\mathcal A$. Moreover, $\dd H=\omega$, and hence
$X(H)=\omega(X)=0$.

Now choose an analytic transversal
$\sigma(s)=(x(s),y(s))$ through $p\in\Gamma_f$ that is
parametrized by $f(\sigma(s))=s$. For sufficiently
small $s>0$, we have
\[
 \frac{\dd}{\dd s}H(\sigma(s))
=\omega_{\sigma(s)}(\sigma'(s))
=s^{-a}\frac{P(\sigma(s))y'(s)-Q(\sigma(s))x'(s)}
 {g(\sigma(s))^b}.
\]
As $s\to0^+$, the quotient tends to
\[
 \frac{\det(X(p),\sigma'(0))}{g(p)^b}\ne0,
\]
since $g(p)\ne0$ and the vectors $X(p)$ and $\sigma'(0)$
are linearly independent by transversality.
Thus $H\circ\sigma$ is strictly monotone for sufficiently
small $s>0$.
By Lemma~\ref{lem:integral-test}, the return map is the
identity for sufficiently small $s>0$, and hence
$\Gamma_f$ is not isolated.
\end{proof}

The preceding two lemmas rule out the possibility that
the divergence is a linear combination of the two cofactors.
Together with the linear independence of the cofactors
established in Lemma~\ref{lem:cofactor-independence}, this
completes the proof of the cofactor-rank theorem for two
invariant algebraic curves.

\begin{proof}[Proof of Lemma~\ref{lem:rank}]
By Lemma~\ref{lem:cofactor-independence}, the two cofactors
are linearly independent and neither is constant.
Suppose, by contradiction, that $K_f,K_g,\Div X$
are linearly dependent. Then
$
 \Div X=aK_f+bK_g
$
for some real constants $a,b$.
By Lemma~\ref{lem:cofactor-exponents}, both $a$ and $b$
are positive integers.
Lemma~\ref{lem:rational-isolation} then implies that
$\Gamma_f$ is not a limit cycle, contrary to the hypothesis.
Therefore, $K_f,K_g,\Div X$ are linearly independent
over $\R$.
\end{proof}

\subsection{Polynomial inverse integrating factors and finite families}

The proof of Lemma~\ref{lem:rational-isolation} relied on
two properties: the logarithmic differentials in the rational
decomposition correspond to polynomials with real coefficients,
and the trajectory segments from a sufficiently small one-sided
transversal to their first return avoid all the poles of the
rational one-form.
We now show that both properties remain valid under the
hypotheses of Theorem~\ref{thm:real-poles}, regardless of
whether the periodic orbit is contained in the zero set
of the inverse integrating factor or is disjoint from it.

\begin{proof}[Proof of Theorem~\ref{thm:real-poles}]
Let $V$ be the polynomial inverse integrating factor.
By the hypothesis on its irreducible factors, we can write
\[
 V=c\prod_{j=1}^{r}h_j^{n_j},
 \quad c\in\R\setminus\{0\},\quad n_j\in\N,
\]
where $h_1,\ldots,h_r$ are pairwise nonassociate,
absolutely irreducible real polynomials.
A constant $V$ corresponds to the empty product ($r=0$).
Then the one-form
$\omega=(-Q\,\dd x+P\,\dd y)/V$ annihilates $X$
on $\{V\ne0\}$. Moreover, since $X(V)=V\Div X$,
it follows as in the proof of
Lemma~\ref{lem:cofactor-closed} that
\[
 \dd\omega=
 \frac{V\Div X-X(V)}{V^2}\,\dd x\wedge\dd y=0
\]
on $\{V\ne0\}$.
Applying Lemma~\ref{lem:rational-decomp} to $\omega$ gives
\[
 \omega=\dd R+\sum_{j=1}^{r}c_j\frac{\dd h_j}{h_j},
 \quad R\in\R(x,y),\quad c_j\in\R,
\]
with all finite poles of $R$ contained in $\{V=0\}$.
Therefore, on each connected component of $\{V\ne0\}$
in the real plane, the function
\[
 H=R+\sum_{j=1}^{r}c_j\log|h_j|
\]
is well defined and single-valued.
Moreover, $\dd H=\omega$, and hence
$X(H)=\omega(X)=0$.

Now consider a periodic orbit $\Gamma$.
Note that each $h_j$ is invariant.
Indeed, writing $V=h_j^{n_j}G$ with $h_j\nmid G$,
the identity $X(V)=V\Div X$ yields
\[
 n_jh_j^{n_j-1}G X(h_j)+h_j^{n_j}X(G)
 =h_j^{n_j}G\Div X,
\]
and hence
\[
 n_jG X(h_j)=h_j\bigl(G\Div X-X(G)\bigr).
\]
Since $h_j$ is irreducible and $h_j\nmid G$, it follows
that $h_j$ divides $X(h_j)$, and so $h_j=0$ is an
invariant algebraic curve.

If $V$ vanishes at one point of $\Gamma$, it
vanishes along the whole orbit.
By Lemma~\ref{lem:abs-irr}, exactly one factor $h_i$
vanishes along $\Gamma$, and $\nabla h_i\ne0$ at every
point of $\Gamma$.
By the implicit function theorem, the zero set of $h_i$
coincides locally with $\Gamma$, while all the remaining
factors are nonzero along $\Gamma$.
By compactness, on either side of $\Gamma$ there exists
a sufficiently small one-sided annular neighborhood of
$\Gamma$ in which $V$ does not vanish.
If instead $V$ does not vanish on $\Gamma$, then by
compactness there exists a neighborhood of $\Gamma$
in which $V$ does not vanish.
In either case, by continuous dependence of solutions
on initial conditions and the invariance of $\Gamma$,
we can choose a sufficiently small one-sided transversal
so that the trajectory segments up to their first return
remain in the chosen neighborhood.

Let $\sigma(s)=(x(s),y(s))$ be an analytic parametrization
of the transversal, with $\sigma(0)\in\Gamma$. Then
\[
 \frac{\dd}{\dd s}H(\sigma(s))
 =\frac{P(\sigma(s))y'(s)-Q(\sigma(s))x'(s)}
 {V(\sigma(s))}.
\]
By transversality, the numerator is nonzero at $s=0$,
and the denominator has a constant nonzero sign for
sufficiently small $s>0$.
Thus $H\circ\sigma$ is strictly monotone for all
sufficiently small $s>0$.
Since $X(H)=0$, it follows from
Lemma~\ref{lem:integral-test} that $\Gamma$ belongs
to a one-sided family of periodic orbits.
Since $\Gamma$ is arbitrary, we conclude that $X$
has no limit cycles.
\end{proof}

To extend the argument to an arbitrary finite family of
invariant algebraic curves, we observe that the pairwise
linear independence of the cofactors does not necessarily
imply the linear independence of the entire family.
We therefore consider a linear relation involving all
the cofactors and analyze its consequences in a
neighborhood of each limit cycle.
Since all the polynomials $F_j$ with $j\ne i$ are nonzero
along the limit cycle contained in $F_i=0$, their
contribution to the transverse density is an analytic,
nonvanishing factor.
This allows us to apply the same local argument as in
the case of two invariant algebraic curves.

\begin{proof}[Proof of Theorem~\ref{thm:rank-main}]
Write $K_i=K_{F_i}$ and fix one limit cycle $\Gamma_i$
on each curve $F_i=0$. By Lemma~\ref{lem:abs-irr},
all polynomials $F_j$ with $j\ne i$ are nonzero on
$\Gamma_i$, and $\nabla F_i\ne0$ at every point of
$\Gamma_i$. In particular, $s=F_i$ can be used as a
local coordinate on an analytic transversal to $\Gamma_i$.

Suppose first that $\sum_{j=1}^{k}b_jK_j=0$, with
$b_j\in\R$. If $b_i\ne0$ for some $i$, consider a
sufficiently small one-sided annular neighborhood of
$\Gamma_i$ on the side where $F_i>0$, in which none
of the polynomials $F_j$ vanishes. In this neighborhood,
the function
\[
 H=\sum_{j=1}^{k}b_j\log|F_j|
\]
satisfies $X(H)=\sum_{j=1}^{k}b_jK_j=0$.
Moreover, along an analytic transversal $\sigma(s)$
parametrized by $F_i(\sigma(s))=s$, we have
\[
 \frac{\dd}{\dd s}H(\sigma(s))
 =\frac{b_i}{s}+\sum_{j\ne i}b_j
      \frac{\dd}{\dd s}\log|F_j(\sigma(s))|
 =\frac{b_i}{s}+O(1),
\]
since $F_j(\sigma(0))\ne0$ for every $j\ne i$.
The derivative has the same sign as $b_i$ for all
sufficiently small $s>0$. Hence $H\circ\sigma$ is
strictly monotone, and Lemma~\ref{lem:integral-test}
implies that $\Gamma_i$ is not a limit cycle,
a contradiction. Thus all $b_j$ vanish, proving
the linear independence of $K_1,\ldots,K_k$.

We now prove that the cofactors together with the
divergence are linearly independent. Suppose, by
contradiction, that
\[
 \Div X=\sum_{j=1}^{k}a_jK_j,\quad a_j\in\R.
\]
(the coefficient of $\Div X$ must be
nonzero since the cofactors are independent).
Set
$
 W=\prod_{j=1}^{k}|F_j|^{a_j}
$
on the complement of the invariant algebraic curves.
By the defining identities for the cofactors, we have
$X(W)=W\Div X$. Hence the one-form
\[
 \omega=\frac{-Q\,\dd x+P\,\dd y}{W}
\]
is closed and annihilates $X$, by the same computation
as in the proof of Lemma~\ref{lem:cofactor-closed}.

On an analytic transversal $\sigma(s)=(x(s),y(s))$
to $\Gamma_i$, parametrized by $F_i(\sigma(s))=s$,
for sufficiently small $s>0$ we have
$
 \sigma^*\omega=s^{-a_i}\chi_i(s)\,\dd s,
$
where
\[
 \chi_i(s)=
 \frac{P(\sigma(s))y'(s)-Q(\sigma(s))x'(s)}
 {\displaystyle\prod_{j\ne i}|F_j(\sigma(s))|^{a_j}}.
\]
Every factor in the denominator is analytic and nonzero
near $s=0$, even for real exponents, since
$F_j(\sigma(s))$ has constant nonzero sign near $s=0$.
The numerator is nonzero at $s=0$ by transversality.
Thus $\chi_i$ is analytic near $0$ and $\chi_i(0)\ne0$.
By Lemma~\ref{lem:closed-return}, the first-return map
preserves this density.
Lemma~\ref{lem:density-exponent} now gives $a_i=1$
if $\Gamma_i$ is hyperbolic, whereas in the nonhyperbolic
case $a_i$ coincides with the multiplicity of the
corresponding fixed point of the return map, which is
at least two.
This argument applies to every $i$ and also covers
the case $k=1$, in which the product in the denominator
of $\chi_i$ is the empty product.
In particular, all the exponents are positive integers.
It follows that
$
 V=\prod_{i=1}^{k}F_i^{a_i}
$
is a real polynomial satisfying
\[
 X(V)=V\sum_{i=1}^{k}a_iK_i=V\Div X.
\]
Since each $F_i$ is absolutely irreducible, every
irreducible factor of $V$ over $\C$ is a constant
multiple of a real polynomial.
Hence Theorem~\ref{thm:real-poles} implies that $X$
has no limit cycles. This contradicts the choice of
the cycles $\Gamma_i$ and proves the linear independence
of $K_1,\ldots,K_k,\Div X$.

Finally, consider any limit cycle on $F_i=0$ and denote
its bounded interior by $\Delta$.
The function $F_i^2$ vanishes on $\partial\Delta$.
It is positive somewhere in $\Delta$, since a nonzero
polynomial cannot vanish on an open set. Hence its
maximum on $\overline\Delta$ is positive and is attained
at an interior point $p$.
At this point, $F_i(p)\ne0$ and
$
 2F_i(p)\nabla F_i(p)=0.
$
The invariance identity gives
\[
 K_i(p)F_i(p)=X(F_i)(p)=0,
\]
and hence $K_i(p)=0$.
The linear independence already established implies
that $K_i\not\equiv0$, and so $K_i$ cannot be constant.
\end{proof}

A similar interior-extremum argument for quadratic
vector fields appears in
\cite[Proposition~7]{LlibreSwirszcz06}.

\subsection{The number of invariant curves and the time mean of a periodic orbit}

We now derive two consequences of the cofactor-rank theorem.
The first follows from the dimension of the polynomial
space containing the cofactors and the divergence, and
provides an upper bound on the number of distinct invariant
algebraic curves containing limit cycles. The second relies
on the affine nature of the cofactors and the divergence
in the quadratic case, allowing us to characterize the
time mean of a periodic orbit as the intersection of two
straight lines in the phase plane.

\begin{proof}[Proof of Corollary~\ref{cor:curve-bound}]
Choose any nonempty finite family of distinct irreducible
invariant algebraic curves containing limit cycles.
By Lemma~\ref{lem:abs-irr}, their defining real irreducible
polynomials are absolutely irreducible.
If $F$ has degree $n$, then $X(F)=P F_x+Q F_y$ has degree
at most $n+d-1$. Comparing with $K_F F$ gives
$\deg K_F\le d-1$ whenever $K_F\ne0$.
The same degree bound holds for $\Div X$.
The monomials of degree $j$ in $x,y$ are
$x^j,x^{j-1}y,\ldots,y^j$, and hence
\[
 \dim\R[x,y]_{\le d-1}
   =\sum_{j=0}^{d-1}(j+1)=\frac{d(d+1)}2,
\]
where $\R[x,y]_{\le d-1}$ is the vector space of
real polynomials in two variables of degree at most $d-1$.
If the family consists of $k$ curves, then
Theorem~\ref{thm:rank-main} gives $k+1$ linearly independent
elements of this space. Therefore,
$
 k\le{d(d+1)}/2-1.
$
Since this bound holds for every finite family of such
curves, it also holds for the total number of distinct
irreducible invariant algebraic curves containing limit
cycles of~$X$.
\end{proof}

The main conclusions of Corollary~\ref{cor:means} require
only that one of the two invariant algebraic curves contains
a periodic orbit. The argument relies on two time-average
identities along this orbit: one relating the cofactor of
the curve containing the orbit to the divergence, and the
other establishing that the cofactor of the second curve
has zero time average.

\begin{proof}[Proof of Corollary~\ref{cor:means}]
Fix a periodic orbit $\Gamma$ on $F_i=0$ with least
period $T$. Write $\gamma(t)$ for the corresponding
solution and $j$ for the other index.
By Lemma~\ref{lem:abs-irr}, the polynomial $F_j$ is
nonzero on $\Gamma$. In fact, a zero of $F_j$ on
$\Gamma$ would force the two distinct irreducible
invariant curves to share the entire orbit.
Thus, by~\eqref{eq:foreign-cofactor},
$\av{K_j}_\Gamma=0$.
By Lemma~\ref{lem:cofactor-avg}, we also have
$\av{K_i}_\Gamma=\av{\Div X}_\Gamma$.
If $\Pi$ is the return map on a transversal to $\Gamma$,
then Liouville's formula applied to the variational
equation gives
\[
 T^{-1}\log\Pi'(0)=\av{\Div X}_\Gamma,
\]
since the tangential multiplier is $1$.

Since the three polynomials are affine, the time-average
identities give
$K_j(m_\Gamma)=0$ and $(\Div X-K_i)(m_\Gamma)=0$.
For an affine function $\ell(x,y)=c+ax+by$, linearity of the
integral gives
\[
\av{\ell}_\Gamma=c+a\av{x}_\Gamma+b\av{y}_\Gamma
=\ell(m_\Gamma).
\]
The two affine functions $K_j$ and $\Div X-K_i$ are
linearly independent by hypothesis.
Both vanish at $m_\Gamma$. After translating this point
to the origin, they become linearly independent
homogeneous linear forms, and so their zero lines have a
unique common point. Therefore,
\eqref{eq:mean-lines-main} determines the time mean
$m_i=m_\Gamma$ from $X,F_1,F_2$ alone.

The characteristic exponent per unit time is
$\Div X(m_i)=K_i(m_i)$. If it were zero, then
$K_1,K_2,\Div X$ would all vanish at $m_i$.
The affine functions vanishing at a fixed point form
a two-dimensional vector space, contradicting the
linear independence of $K_1,K_2,\Div X$ (if the fixed point is $(x_0,y_0)$, then every affine function
has the form $a(x-x_0)+b(y-y_0)$, and so only the two coefficients
$a,b$ are free).
Hence $\Pi'(0)\ne1$, thus proving hyperbolicity.
The common characteristic exponent implies that all
periodic orbits on this curve have the same stability
type.
Finally, if both curves contain a periodic orbit and
their time means coincide at a point $m$, applying
\eqref{eq:mean-lines-main} to each curve gives
$K_1(m)=K_2(m)=\Div X(m)=0$, leading to the same
contradiction.
\end{proof}

The following example, based on the classical normal
form for the Bautin bifurcation
(see \cite[Section~8.3]{Kuznetsov98}), illustrates
several aspects of our results.
We construct a polynomial vector field of degree five
with two nested limit cycles lying on distinct
irreducible invariant algebraic curves.
Although the corresponding cofactors and the divergence
are linearly independent, the two limit cycles have
the same time mean, showing that the quadratic hypothesis
in Corollary~\ref{cor:means} cannot in general be omitted.
Moreover, the vector field admits a polynomial inverse
integrating factor whose factorization over $\C$ shows
that the hypothesis on the irreducible factors in
Theorem~\ref{thm:real-poles} cannot in general be omitted.

\begin{example}\label{ex:quintic}
Set $u=x^2+y^2$, $h(u)=(u-1)(u-4)$, and consider
\[
 \dot x=-y+xh(u),\quad \dot y=x+yh(u).
\]
Here $\dot u=2u h(u)$ and, for $r=\sqrt u>0$,
\[
 \dot r=r h(r^2),\quad
 \dot\theta=\frac{x\dot y-y\dot x}{r^2}=1.
\]
It follows that the circles $r=1$ and $r=2$ are
periodic orbits of period $2\pi$.
They are isolated because the radial velocity has a
simple zero at each of these radii.
At a positive root $a$ of $h$, the derivative of the
radial velocity at $r=\sqrt a$ is $2a h'(a)$.
Writing $r=\sqrt a+\rho$ gives
$\dot\rho=2a h'(a)\rho+O(\rho^2)$, and so a small radial
perturbation has linear multiplier
$\exp(2\pi\,2a h'(a))$.
The two transverse characteristic exponents per
unit time are $-6$ and $24$, respectively.
The first circle attracts nearby orbits, while the
second repels them.

Both polynomials $F_1=u-1$ and $F_2=u-4$ are absolutely
irreducible: their projective closures
$x^2+y^2-a z^2=0$, $a=1,4$, are nonsingular conics,
while a product of two linear forms would be singular
at the intersection of the two lines.
Dividing $X(u)$ by $u-1$ and by $u-4$ gives their
respective cofactors. Differentiating the components
of $X$ gives
\[
 K_1=2u(u-4),\quad K_2=2u(u-1),\quad
 \Div X=2h(u)+2u h'(u)=6u^2-20u+8.
\]
A relation $aK_1+bK_2+c\Div X=0$ evaluated at
$u=0$ gives $8c=0$. Evaluating next at $u=1$ and $u=4$
gives $-6a=0$ and $24b=0$, respectively. Thus all three
polynomials are linearly independent, as asserted by
Theorem~\ref{thm:rank-main}.

For either circle, we can write
$\gamma(t)=\sqrt a(\cos t,\sin t)$.
Integrating over $[0,2\pi]$ gives $m_\Gamma=(0,0)$
for both periodic orbits.
This illustrates the importance of the affine nature
of the cofactors in Corollary~\ref{cor:means}:
on the first circle, for instance,
$\av{K_1}_\Gamma=-6$, whereas $K_1(m_\Gamma)=0$.

Finally, $V=u h(u)$ is a polynomial inverse integrating
factor. Indeed,
\[
 X(V)=(h+u h')X(u)=V(2h+2u h')=V\Div X.
\]
The factor $u=(x+iy)(x-iy)$ has two conjugate complex
linear factors. Neither is a constant multiple of a
real polynomial, and so the hypothesis of
Theorem~\ref{thm:real-poles} is not satisfied.
\end{example}

The same construction illustrates the cofactor-rank
theorem for any positive integer $k$.
Take $h(u)=\prod_{j=1}^k(u-a_j)$ with
$0<a_1<\cdots<a_k$.
The resulting vector field has degree $2k+1$, and the
radial velocity has a simple positive zero at each
$r=\sqrt{a_j}$.
The $k$ circles therefore give $k$ distinct absolutely
irreducible invariant algebraic curves containing
hyperbolic limit cycles.
The independence can be checked for every~$k$: we have
$K_j(u)=2u\prod_{\ell\ne j}(u-a_\ell)$, and so
$K_j(a_i)=0$ for $j\ne i$, while
$K_i(a_i)=2a_i h'(a_i)\ne0$.
At $u=0$, every cofactor vanishes and
$\Div X=2h(0)\ne0$. Evaluating a linear relation at
$0,a_1,\ldots,a_k$ thus forces all its coefficients to vanish.
For realizations of more general finite configurations,
including prescribed periods and multiplicities, see~\cite{MBPS16}.

\section{Application to nested algebraic limit cycles of quadratic vector fields}\label{sec:proof-architecture}

\subsection{Geometry of quadratic periodic orbits}

We begin by recalling some geometric properties of periodic
orbits of quadratic vector fields that will be used in the
proof of Theorem~\ref{thm:main}. The first lemma establishes
that each periodic orbit encloses a unique equilibrium,
so that two nested periodic orbits necessarily enclose the
same equilibrium. The next two lemmas concern the intersection
of straight lines with periodic orbits and will be used to
derive sign restrictions on affine functions along these orbits.

\begin{lemma}
\label{lem:enclosed-equilibrium}
Let $X=P\partial_x+Q\partial_y$ be a real planar
polynomial vector field of degree at most two, and
let $\Gamma$ be a periodic orbit of $X$.
The bounded interior $\Delta$ of $\Gamma$ is convex
and contains exactly one equilibrium $p$.
The two eigenvalues of $DX(p)$ are nonreal, and therefore
$
 \det DX(p)>0.
$
In particular, $p$ is a simple (nondegenerate)
common zero of $P$ and $Q$.
\end{lemma}

\begin{proof}
For coprime components of degree at most two, with at least
one of them quadratic, these assertions follow from
Theorems~1, 2 and~6 of \cite{Coppel66}.
The proof of Theorem~6 in that paper excludes every real
eigenvalue, including zero.
See also \cite[Lemma~1(i)]{CGL87} and
\cite[proof of Theorem~5.1]{Gasull24}.

For completeness, we note that a vector field of degree
at most one admitting a periodic orbit is an affine center,
and its periodic orbits are ellipses.
If a quadratic vector field with a periodic orbit has
a nonconstant common factor, then this factor must be
affine, since a constant vector field multiplied by a
scalar function has straight trajectories.
Its zero line consists of equilibria and is therefore
disjoint from $\overline\Delta$, since any line intersecting
$\overline\Delta$ must also intersect its boundary.
Dividing by the common factor gives an affine vector
field with the same periodic orbit, up to a reparametrization
of time. The affine case then gives the convexity of
$\Delta$ and the existence of a unique equilibrium in
$\Delta$. At this equilibrium, the Jacobian of the
original vector field is a nonzero real scalar multiple
of that of the affine vector field.
Indeed, if $X=hY$ and $Y(p)=0$, then
$DX(p)=h(p)DY(p)$. The terms containing derivatives of $h$
vanish at~$p$, and multiplication by the nonzero real number
$h(p)$ preserves the nonreality of the eigenvalues.
\end{proof}

The following observation will be used in
Lemma~\ref{lem:lines} to study lines passing through pairs
of equilibria and in Lemma~\ref{lem:same-lines} to study
lines intersecting the bounded interiors of two periodic
orbits.

\begin{lemma}
\label{lem:crossing-signs}
Let $\Gamma$ be a periodic orbit of a continuously
differentiable planar vector field $X$, and let $L$
be a real affine line intersecting $\Gamma$ transversely.
If $p,q$ are the endpoints of a connected component of
$L\cap\Delta$, where $\Delta$ is the bounded interior
of~$\Gamma$, then
$
 (X(p)\cdot N)(X(q)\cdot N)<0
$
for every nonzero normal vector $N$ to $L$.
\end{lemma}

\begin{proof}
Choose orthonormal coordinates with $L=\{y=0\}$ and
order the endpoints $p,q$ by increasing $x$.
The open segment lies in $\Delta$ to the right of $p$
and to the left of $q$.
Along a positively oriented periodic orbit, the interior
lies to the left of the velocity vector, and so its
$y$-component is negative at $p$ and positive at $q$.
A negatively oriented periodic orbit reverses both signs.
Since every normal vector to $L$ is vertical, we obtain
the desired inequality.
\end{proof}

For a quadratic vector field, the normal component of
the vector field along a straight line is a polynomial
of degree at most two in an affine coordinate on the line.
If the line passes through two distinct equilibria and
is not invariant, these equilibria account for all the
zeros of the normal component.
Combining this observation with the preceding lemma,
we obtain the following restrictions on lines passing
through two exterior real equilibria or through a pair
of nonreal conjugate equilibria.

\begin{lemma}
\label{lem:lines}
Let $X=P\partial_x+Q\partial_y$ be a real planar
polynomial vector field of degree at most two, and let
$\Gamma$ be a periodic orbit of $X$ with bounded
interior $\Delta$.
Then the following statements hold:
\begin{enumerate}[label=(\roman*)]
\item
The line through two distinct real equilibria outside
$\overline\Delta$ does not intersect $\Gamma$.
\item
The real affine line determined by two nonreal conjugate
equilibria of the complexification of $X$ does not
intersect $\Gamma$.
\end{enumerate}
\end{lemma}

\begin{proof}
In (ii), the unique complex affine line through the
conjugate points is invariant under complex conjugation
and is therefore the complexification of a real affine
line.
In either case, choose real affine coordinates with
$L=\{y=0\}$. The normal component $Q(x,0)$ has degree
at most two and vanishes at the two specified points.
If it vanishes identically, then $L$ is invariant and
no periodic orbit can intersect it.
Otherwise, these are all its zeros, and none lies in
$\overline\Delta\cap L$.
Any intersection of $\Gamma$ with $L$ would therefore
be transverse and would give rise to a connected
component of $L\cap\Delta$.
By Lemma~\ref{lem:crossing-signs}, the normal components
of the vector field at its endpoints have opposite signs.
By continuity, the normal component must therefore vanish
at some point between the two endpoints, contradicting
the absence of zeros in the intersection $\Delta\cap L$.
\end{proof}

\subsection{Local cofactor constraints and analytic branches}

The leading homogeneous terms in the invariance equation
provide a relation between the value of the cofactor at
an equilibrium and the eigenvalues of the linearized
vector field. Under suitable conditions on the ratio
of these eigenvalues, the possible local branches of
an invariant algebraic curve, and hence the possible
values of its cofactor, can be characterized explicitly.
The following two lemmas will be used to study the
equilibrium enclosed by the limit cycles, as well as
other equilibria at which the invariant algebraic
curves may intersect.

\begin{lemma}\label{lem:local}
Let $p$ be an equilibrium of an analytic planar
vector field $X$, and let $h=0$ be a reduced
invariant analytic curve with analytic cofactor $K_h$.
If $h(p)\ne0$, then $K_h(p)=0$.
If $h(p)=0$ and $h_r$ is the first nonzero
homogeneous term of $h$ in local coordinates $z$
centered at $p$, then
\begin{equation}\label{eq:lowest}
 (Az)\cdot\nabla h_r=K_h(p)h_r,
 \quad A=DX(p).
\end{equation}
Suppose further that $h(p)=0$, that $X$ is a polynomial
vector field with coprime components over $\C$,
that $h\in\C[x,y]$ is irreducible, and that $A$ has
eigenvalues $\mu,\nu$ with $\nu\ne0$ and
$\mu/\nu\notin\Q^+$.
Let $L_\mu,L_\nu$ be nonzero linear forms satisfying
\[
 (Az)\cdot\nabla L_\mu=\mu L_\mu,\quad
 (Az)\cdot\nabla L_\nu=\nu L_\nu.
\]
Then $h_r$ is proportional to $L_\mu$, $L_\nu$,
or $L_\mu L_\nu$, and $K_h(p)$ is equal to $\mu$,
$\nu$, or $\mu+\nu$, respectively.
In the first two cases, the curve has one smooth
local analytic branch, while in the third case it
has two smooth transverse local analytic branches.
\end{lemma}

\begin{proof}
Evaluating $X(h)=K_hh$ at $p$ gives $K_h(p)=0$ if
$h(p)\ne0$.
When $h(p)=0$, comparing the homogeneous terms of
degree $r$ gives~\eqref{eq:lowest}.
Indeed, we have $X(z)=Az+O(|z|^2)$ and
$h(z)=h_r(z)+O(|z|^{r+1})$, while
$K_h(z)=K_h(p)+O(|z|)$. Every other product in the
invariance equation has degree at least $r+1$.
The possible tangent cones and corresponding
local branch decompositions follow from
\cite[Lemmas~11--12 and Theorem~14]{CGG05}.
By~\eqref{eq:lowest}, the cofactor value corresponding
to $h_r=L_\eta$ is $\eta$, whereas that corresponding
to $h_r=L_\mu L_\nu$ is $\mu+\nu$.
\end{proof}

The following lemma establishes, under a nonresonance
condition, the uniqueness of a smooth analytic invariant
branch tangent to a given eigendirection.
It follows from the formal classification in
\cite[Theorem~7(a),(b)(ii)--(iii)]{CGG05}, since every
smooth analytic invariant branch determines a formal
invariant branch with the same tangent direction.

\begin{lemma}
\label{lem:unique-branch}
Let $Y$ be a real or complex analytic planar vector
field with an equilibrium $p$ and two distinct
eigenvalues $\lambda,\tau$.
If
$m\lambda-\tau\ne0$ for every integer $m\ge2$,
then there exists
at most one germ of a smooth analytic invariant curve passing through $p$ and tangent to the
$\lambda$-eigendirection.
\end{lemma}

\subsection{The nested configuration and its enclosed focus}

We proceed by contradiction and suppose that $X$ has
two nested algebraic limit cycles $\Gamma_f$ and $\Gamma_g$
lying on distinct irreducible invariant algebraic curves
$f=0$ and $g=0$, respectively. By Lemma~\ref{lem:abs-irr},
we may take $f,g\in\R[x,y]$ to be absolutely irreducible.

We first show that the components $P$ and $Q$ of the
quadratic vector field must be coprime over $\C$.
Suppose that they have a nonconstant common factor
$h\in\R[x,y]$. Dividing both components by $h$ yields
a polynomial vector field of degree at most one.
Since the zero set of $h$ consists of equilibria of $X$,
the polynomial $h$ does not vanish in a sufficiently
small neighborhood of either limit cycle. Thus, locally,
dividing by $h$ amounts to a reparametrization of time,
possibly reversing the orientation of the trajectories,
and preserves the isolation of the periodic orbits.
This contradicts the fact that a planar polynomial
vector field of degree at most one has no limit cycles.

Therefore, $P$ and $Q$ are coprime over $\R$.
They are also coprime over $\C$. Indeed, if they had
a common complex irreducible factor, then either this
factor would be associate to its conjugate and could
be multiplied by a nonzero constant to obtain a real
common factor, or its product with its conjugate
would be a nonconstant real common factor. Both
possibilities contradict coprimality over $\R$.

By Lemma~\ref{lem:enclosed-equilibrium}, each periodic
orbit encloses exactly one equilibrium. Since the two
limit cycles are nested, the equilibrium enclosed by
the inner cycle is also contained in the bounded
interior of the outer cycle. Hence both limit cycles
enclose the same equilibrium, which we denote by $p$.
Moreover, by the same lemma, $p$ is simple and the
eigenvalues of $DX(p)$ are nonreal.

By Lemma~\ref{lem:rank}, the affine polynomials
$K_f$, $K_g$ and $\Div X$ are linearly independent
over $\R$. Define
\[
 D:=K_f+K_g-\Div X.
\]
The linear independence of these polynomials, together
with the time-average identities in
Lemma~\ref{lem:cofactor-avg}, gives
\begin{equation}\label{eq:D-global}
 D\not\equiv0,\quad
 \av{D}_{\Gamma_f}=\av{D}_{\Gamma_g}=0.
\end{equation}

Our first application of the linear independence of
$K_f$, $K_g$ and $\Div X$ is to show that the common
equilibrium $p$ must be a hyperbolic focus. Indeed, as
we show in the following lemma, if the eigenvalues
of $DX(p)$ were purely imaginary, then both cofactors
and the divergence would vanish at $p$, contradicting
their linear independence as affine polynomials.

\begin{lemma}
\label{lem:nonweak-focus}
Let $X$ be a real quadratic polynomial vector field
with two distinct algebraic limit cycles $\Gamma_f$
and $\Gamma_g$ lying on distinct absolutely irreducible
invariant algebraic curves $f=0$ and $g=0$.
Suppose that both cycles enclose the same equilibrium
$p$, whose linearization has nonreal eigenvalues.
Then
\begin{equation}\label{eq:nonweak-focus}
 \sigma:=\tr DX(p)\ne0.
\end{equation}
In particular, $p$ is a hyperbolic focus.
\end{lemma}

\begin{proof}
Suppose that $\sigma=0$. Then $K_h(p)=0$ for both
$h=f$ and $h=g$. Indeed, this follows by evaluating
$X(h)=K_hh$ at $p$ when $h(p)\ne0$, and from
\cite[Lemma~16]{CGG05} when $h(p)=0$.
Therefore, $K_f,K_g,\Div X$ all belong to the
two-dimensional vector space of affine polynomials
vanishing at $p$, contradicting their linear independence
established in Lemma~\ref{lem:rank}.
Indeed, an affine function vanishing at $p=(p_x,p_y)$
has the form $a(x-p_x)+b(y-p_y)$ and is determined by
just two coefficients.
\end{proof}

Since $D$ has zero time average along both limit cycles,
its zero line must intersect each of them. Combining this
observation with the geometric properties established in
Lemma~\ref{lem:lines}, we obtain restrictions on the
possible equilibria at which $D$ can vanish.

\begin{lemma}
\label{lem:affine-twozeros}
Let $\Gamma$ be a periodic orbit of a real quadratic
vector field, with bounded interior $\Delta$, and
let $D$ be a nonzero real affine function such that
$\av{D}_\Gamma=0$.
Then $D$ cannot vanish at two distinct real equilibria
lying outside $\overline\Delta$, nor at a pair of
nonreal conjugate equilibria.
\end{lemma}

\begin{proof}
The affine function $D$ is nonconstant, since a constant
function with zero time average would vanish identically.
Its zero line intersects $\Gamma$, because a continuous
function that does not vanish on a periodic orbit has
constant nonzero sign and hence a nonzero time average.
If $D$ vanished at either pair of equilibria in the
statement, its zero line would be the real line determined
by that pair. Lemma~\ref{lem:lines} excludes such an
intersection with $\Gamma$.
\end{proof}

The local structure of invariant algebraic curves near an
equilibrium imposes restrictions on the values of their
cofactors at that point. The following lemma describes
these restrictions when the eigenvalues of the linearized
vector field are nonreal, when exactly one eigenvalue
is zero, and when both eigenvalues are zero.

\begin{lemma}
\label{lem:local-branch}
Suppose that $f,g$ are real defining polynomials of
two distinct absolutely irreducible invariant algebraic
curves of a real quadratic vector field, each containing
an algebraic limit cycle.
\begin{enumerate}[label=(\roman*)]
\item If $p$ is a real equilibrium with eigenvalues
$a\pm i\omega$, $\omega\ne0$, then at most one of the
curves $f=0$ and $g=0$ passes through $p$.
For a curve $h=0$ passing through $p$, we have
$K_h(p)=2a=\tr DX(p)$.
\item If $p$ is an equilibrium with eigenvalues $0,\nu$,
with $\nu\ne0$, then $K_f(p),K_g(p)\in\{0,\nu\}$,
and at least one of the two values is zero.
\item If both eigenvalues of $DX(p)$ vanish, then
$K_f(p)=K_g(p)=0$.
\end{enumerate}
\end{lemma}

\begin{proof}
Assertion~(i) follows from \cite[Lemma~16]{CGG05}.

For~(ii), evaluating the invariance equation at $p$
gives a zero cofactor value for any curve not passing
through $p$. For a curve passing through $p$,
Lemma~\ref{lem:local} gives the possible cofactor values
$0$ and $\nu$.
If both curves pass through $p$, then, by
Lemma~\ref{lem:local}, their local analytic branches
are smooth and tangent to the eigendirections of $DX(p)$.
By Lemma~\ref{lem:unique-branch}, there is at most one
smooth analytic invariant branch tangent to each
eigendirection. Since two distinct irreducible algebraic
curves cannot share a local analytic branch by
B\'ezout's theorem, each curve has exactly one local
branch, and these branches are tangent to different
eigendirections.
A common branch would give infinitely many common points
near $p$, while B\'ezout's theorem gives only finitely
many intersections for distinct irreducible algebraic curves. Hence their cofactor values are
$0$ and $\nu$, in some order.

For~(iii), evaluating the invariance equation at $p$
again gives a zero cofactor value for any curve not
passing through $p$. The linear part of the vector field
is either zero or, in suitable coordinates, is
$v\partial_u$. Its action on homogeneous polynomials
of any fixed degree is nilpotent.
For a monomial $u^iv^{r-i}$, this action gives
$i u^{i-1}v^{r-i+1}$. Each application lowers the exponent
of $u$, and so after $r+1$ applications the result is zero.
This shows that the only possible eigenvalue is zero.
 Thus~\eqref{eq:lowest}
gives $K_h(p)=0$ for each curve passing through $p$.
\end{proof}

Combining the preceding local restrictions on the cofactor
values with Corollary~\ref{cor:means}, we establish conditions
under which the time mean of a limit cycle coincides with
the enclosed focus. The characterization of this mean as
the unique common zero of two affine polynomials will be
particularly useful in excluding the existence of multiple
equilibria.

\begin{lemma}
\label{lem:focus-mean}
Under the assumptions of this subsection, let
$p=(p_x,p_y)$ be the common focus enclosed by
$\Gamma_f$ and $\Gamma_g$. If $f(p)=0$, then $g(p)\ne0$,
\[
 K_f(p)=\sigma,\quad K_g(p)=D(p)=0,
 \quad \sigma:=\tr DX(p),\quad D=K_f+K_g-\Div X,
\]
and
\begin{equation}\label{eq:zeroavg}
 \av{x-p_x}_{\Gamma_f}
 =\av{y-p_y}_{\Gamma_f}=0.
\end{equation}
The same conclusion, with $f$ and $g$ interchanged,
holds if $g(p)=0$.
\end{lemma}

\begin{proof}
By Lemma~\ref{lem:local-branch}(i), the two invariant
curves cannot both pass through the focus $p$.
Thus $f(p)=0$ implies that $g(p)\ne0$, and the same
lemma gives $K_f(p)=\sigma$.
Since $p$ is an equilibrium, evaluating
$X(g)=K_gg$ at $p$ gives $K_g(p)=0$. Therefore,
\[
 D(p)=K_f(p)+K_g(p)-\Div X(p)=0.
\]
We have $K_g(p)=0$ and $(\Div X-K_f)(p)=0$.
By Corollary~\ref{cor:means}, the time mean of
$\Gamma_f$ is the unique common zero of these two
affine polynomials. Hence this mean is equal to $p$,
which gives~\eqref{eq:zeroavg}.
Interchanging $f$ and $g$ proves the assertion when
$g(p)=0$.
\end{proof}

By \cite[Theorem~2.2]{LV18}, a quadratic polynomial
vector field possessing an invariant real affine line
has at most one limit cycle. Under our assumption that
$X$ has two limit cycles, no such invariant line can
therefore exist.

The proof of Theorem~\ref{thm:main} is based on two
complementary arguments concerning finite equilibria
and equilibria at infinity.

\begin{enumerate}[label=(\alph*)]
\item \emph{Finite equilibria.}
Although the common enclosed focus $p$ is simple,
the other finite equilibria could \emph{a priori}
be multiple. We first rule out this possibility.
We then show that $P$ and $Q$ cannot have four
distinct simple common zeros in $\C^2$.
Since $P$ and $Q$ have real coefficients and $p$
is a real equilibrium, it suffices to consider
two configurations: four real equilibria, or two
real equilibria and a pair of nonreal conjugate
equilibria.

\item \emph{Equilibria at infinity.}
Let $P_2$ and $Q_2$ denote the homogeneous components
of degree two of $P$ and $Q$, respectively.
A common zero of $P_2$ and $Q_2$ in $\mathbb P^1(\C)$
corresponds to an intersection of the degree-two
homogenizations of $P$ and $Q$ on the line at infinity.
Combining the cofactor-rank theorem with the restrictions
on the cofactor values at infinity, we show that no
such intersection can occur.
\end{enumerate}

The first argument is developed in
Theorem~\ref{thm:finite}, which establishes that all
finite equilibria are simple and that there cannot
be four distinct finite equilibria in $\C^2$.
Theorem~\ref{thm:infinity} excludes intersections of
the degree-two homogenizations of $P$ and~$Q$ on
the line at infinity.

Since $P$ and $Q$ are coprime over $\C$ and at least
one of them has degree two, their degree-two
homogenizations have no common irreducible factor.
B\'ezout's theorem then implies that they have exactly
four common zeros in the complex projective plane,
counted with multiplicity.
By Theorem~\ref{thm:infinity}, all these zeros are finite,
and by Theorem~\ref{thm:finite}, they are simple.

\subsection{Finite equilibria}

We begin by studying the common zeros of $P$ and $Q$
in the affine plane. Although the enclosed focus $p$
is already known to be simple, the possibility of other
finite equilibria having higher multiplicity must still
be ruled out. Once this is established, we show that
$P$ and $Q$ cannot have four distinct common zeros in
$\C^2$. These two conclusions constitute the content
of the following theorem.

\begin{theorem}
\label{thm:finite}
Suppose that there exist two limit cycles as in
Theorem~\ref{thm:main}.
Then the following assertions hold:
\begin{enumerate}[label=(\roman*)]
\item Every finite equilibrium of the quadratic
vector field is simple.
\item The equations $P=Q=0$ cannot have four
distinct simple common zeros in $\C^2$.
\end{enumerate}
\end{theorem}

We first establish two lemmas that will be used
in the analysis of finite equilibria.
The first also applies at infinity, and so we give its projective
form.
We use homogeneous coordinates $[U:V:Z]$. The affine plane is the chart $Z\ne0$, with $x=U/Z$, $y=V/Z$, while $Z=0$ is the line at infinity.
 For an affine function $K$, let
$\tilde K(U,V,Z)=ZK(U/Z,V/Z)$. Similarly, set
$P^{\mathrm h}=Z^2P(U/Z,V/Z)$ and $Q^{\mathrm h}=Z^2Q(U/Z,V/Z)$,
always using degree two even when one component is linear. At a finite
point $Z=1$ these are the original polynomials. At a point at infinity
$Z=0$, note that $P^{\mathrm h},Q^{\mathrm h}$ have values $P_2(U,V),Q_2(U,V)$.

\begin{lemma}\label{lem:twozeros}
Suppose that a coprime real quadratic vector field has a limit cycle on
each of two distinct irreducible real invariant curves $f=0,g=0$.
For either $h=f$ or $h=g$ one has
\begin{equation}\label{eq:two-point}
 \#\bigl\{q\in\mathbb P^2(\C):
 P^{\mathrm h}(q)=Q^{\mathrm h}(q)=\tilde K_h(q)=0\bigr\}\le1 .
\end{equation}
In particular, neither $K_f$ nor $K_g$ can vanish at two distinct real
equilibria, nor at a pair of nonreal conjugate equilibria.
\end{lemma}

\begin{proof}
By a criterion in~\cite[Theorem~2]{CGL01}, two such projective zeros
for a real invariant algebraic curve of degree at least two force
every limit cycle to lie on that curve. Both curves here have degree at least
two, since a straight line cannot carry a periodic orbit. Applying the criterion to either curve would place the
limit cycle on the other curve in their intersection. However,
by absolute irreducibility and B\'ezout's theorem, this intersection
consists of finitely many points. This gives the bound in~\eqref{eq:two-point}.
\end{proof}

The next lemma ensures that no three
distinct equilibria are collinear, a property used
in the choice of coordinates in Lemma~\ref{lem:four-basis}.

\begin{lemma}
\label{lem:three-collinear}
Let $P,Q\in\C[x,y]$ have degree at most two and no
nonconstant common factor. Then no three distinct common zeros
of $P,Q$ belong to the same complex affine line.
\end{lemma}
\begin{proof}
The restrictions of the polynomials $P,Q$ to a complex affine line have degree at
most two. Three distinct common zeros on that line would make both
restrictions identically zero, and so its linear equation would divide
both $P$ and $Q$, contrary to coprimality.
\end{proof}

\subsubsection{Exclusion of multiple finite equilibria}

If an equilibrium other than the enclosed focus had
multiplicity greater than one, the linearization there would have nontrivial kernel. Choosing
coordinates adapted to this kernel gives the factor $1-x$ that we use
in the periodic-average argument.

\begin{lemma}
\label{lem:multiple-normal}
Suppose that there exist two limit cycles as in Theorem~\ref{thm:main}, and translate their common focus to $p=0$. If $q\ne0$ is a multiple isolated finite
equilibrium of the quadratic vector field $X=X_1+X_2$, then $q$ is real
and $DX(q)$ has rank one.
In a suitable invertible real linear coordinate system, with
$p=(0,0)$ and $q=(1,0)$, the field has the exact form
\begin{equation}\label{eq:multipleform}
\begin{aligned}
 P(x,y)&=(1-x)(\alpha x+\beta y)+e y^2,\quad
 Q(x,y)=(1-x)(\gamma x+\delta y)+h y^2.
\end{aligned}
\end{equation}
\end{lemma}

\begin{proof}
Since the focus $p=0$ is simple and $P,Q$ are
coprime polynomials of degree at most two, B\'ezout's theorem implies
that the sum of the intersection multiplicities
of their isolated common zeros in $\C^2$ is
at most four. Recall that a simple equilibrium
has intersection multiplicity one, while an
isolated multiple equilibrium has intersection
multiplicity at least two.
If $q$ were nonreal, its conjugate would also be
multiple, and together with the simple focus they would
contribute at least $2+2+1=5$, a contradiction. Hence $q$ is real.

Write $X(z)=Az+X_2(z)$, where $A=DX(0)$ and $X_2$ is
homogeneous of degree two. Since $X(q)=0$, we have
$X_2(q)=-Aq$. Euler's identity gives
\[
 \begin{aligned}
 DX(q)q&=Aq+DX_2(q)q=Aq+2X_2(q)=-Aq\ne0,
 \end{aligned}
\]
because $A$ is invertible and $q\ne0$. Since $q$ is multiple,
$DX(q)$ is singular; hence it has rank one and
$q\notin\ker DX(q)$.

Choose a nonzero real vector $w\in\ker DX(q)$. The vectors
$q,w$ are independent, and so we take them as a real coordinate basis.
Then $p=(0,0)$, $q=(1,0)$ and
$DX(q)(0,1)^{\mathsf T}=0$. In these coordinates write
\[
 \begin{aligned}
 P&=\alpha x+\beta y+a_{20}x^2+a_{11}xy+ey^2,\quad
 Q=\gamma x+\delta y+c_{20}x^2+c_{11}xy+hy^2.
 \end{aligned}
\]
The equilibrium condition $X(1,0)=0$ gives
$a_{20}=-\alpha$ and $c_{20}=-\gamma$; the kernel
condition $DX(1,0)(0,1)^{\mathsf T}=0$ gives
$a_{11}=-\beta$ and $c_{11}=-\delta$.
Finally, substitution yields \eqref{eq:multipleform}.
\end{proof}

In these coordinates we can compare the sign of $1-x$ on a cycle
with the average of its logarithmic derivative. This will exclude the
multiple equilibrium of Lemma~\ref{lem:multiple-normal}.

\begin{proposition}\label{prop:multiple}
If there exist two limit cycles as in Theorem~\ref{thm:main},
then $P$ and $Q$ have no multiple isolated finite common zero.
\end{proposition}

\begin{proof}
Suppose that there exists an additional multiple isolated equilibrium~$q$. By Lemma~\ref{lem:multiple-normal}, it is real, and
we may assume that $p=(0,0)$, $q=(1,0)$ and that \eqref{eq:multipleform} holds.
Since $DX(q)$ has rank one, its eigenvalues are $0,\nu$,
possibly with $\nu=0$. Lemma~\ref{lem:local-branch}(ii)--(iii)
implies that at least one of $K_f(q),K_g(q)$ vanishes.
Relabeling if necessary, suppose $K_f(q)=0$.

If $f(p)\ne0$, evaluating $X(f)=K_ff$ at the equilibrium
$p$ yields $K_f(p)=0$, contrary to Lemma~\ref{lem:twozeros}.
Thus $f(p)=0$, and Lemma~\ref{lem:focus-mean} gives
$
 \av x_{\Gamma_f}=\av y_{\Gamma_f}=0.
$
Set $U=1-x$. Since $U_x=-1$ and $U_y=0$,
the normal form \eqref{eq:multipleform} gives
\begin{equation}\label{eq:multipleU}
\begin{aligned}
 X(U)&=P\,U_x+Q\,U_y=-P=-U(\alpha x+\beta y)-ey^2.
\end{aligned}
\end{equation}
If $e=0$, equation~\eqref{eq:multipleU} makes $U=0$ an invariant line,
which was excluded above. Hence $e\ne0$. At any zero of $U$ on
$\Gamma_f$, one has $y\ne0$, since $(1,0)$ is an equilibrium. At every
such zero the derivative along the orbit would therefore be $-ey^2$,
with the same strict sign. A periodic function with a simple crossing
of zero must also cross back, and so $U$ has no zero on $\Gamma_f$.
It has constant sign there, and
$\av U_{\Gamma_f}=1-\av x_{\Gamma_f}=1$ gives $U>0$ on $\Gamma_f$, and so we may consider
$\log U$ in a neighborhood of the orbit.
By the chain rule and \eqref{eq:multipleU}, we obtain
\[
\begin{aligned}
 X(\log U)
 &=\frac{X(U)}{U}=-\alpha x-\beta y-e\frac{y^2}{U}.
\end{aligned}
\]
Now we take the time mean of $ X(\log U)$.
Periodicity, Lemma~\ref{lem:avg-rules}, and the zero mean
identities thus give
\[
 0=\av{X(\log U)}_{\Gamma_f}
 =-e\av{y^2/U}_{\Gamma_f}.
\]
Since $U>0$ along $\Gamma_f$, the function $y^2/U$
is continuous and nonnegative on $\Gamma_f$. Moreover,
it cannot vanish identically since otherwise the
periodic orbit $\Gamma_f$ would be contained in the
 line $y=0$, which is impossible for a
nonconstant periodic orbit. Thus, by
Lemma~\ref{lem:avg-rules}, we have
$ \av{y^2/U}_{\Gamma_f}>0$.
Since $e\ne0$, this contradicts the identity
$ 0=-e\av{y^2/U}_{\Gamma_f}$.
\end{proof}

\subsubsection{Exclusion of four distinct simple affine equilibria}

Having excluded multiple finite equilibria, we now show
that $P$ and $Q$ cannot have four distinct common zeros
in $\C^2$. Once common zeros at infinity have also been
excluded, this result will yield the desired contradiction
with B\'ezout's theorem.

\begin{proposition}\label{prop:simple}
Under the assumptions of this subsection, $P$ and $Q$
cannot have four distinct simple common zeros in $\C^2$.
\end{proposition}

To prove Proposition~\ref{prop:simple}, we distinguish
two cases. Since the enclosed focus is real and nonreal
equilibria occur in complex conjugate pairs, the four
equilibria must have one of the following configurations:
\begin{enumerate}[label=(\roman*)]
\item \emph{Two real equilibria and a pair of nonreal
conjugate equilibria.}
This configuration is ruled out in
Lemma~\ref{lem:nonreal-four}.

\item \emph{Four real equilibria.}
In this case, we first combine Lemmas~\ref{lem:focus-mean}
and~\ref{lem:fourmean} to show that neither invariant
algebraic curve contains the enclosed focus $p$.
We then establish in Lemma~\ref{lem:fourreal-geometry}
an identity involving the two cofactors and the
divergence, with two real parameters $a$ and $b$.
The restrictions on the cofactor values at the saddle
and at the repelling node imply that $a>0$, while the
positivity of the time average of a suitable affine
function along a limit cycle yields $b>0$.
The positivity of both parameters allows us to apply
the weighted divergence criterion in
Lemma~\ref{lem:weighted-dulac}, obtaining the desired
contradiction.
\end{enumerate}
We first establish a preliminary result that follows
from Theorems~13 and~15 of~\cite{CGG05}.

\begin{lemma}
\label{lem:transverse-cof}
Let $p\in\C^2$ be a simple equilibrium of the
complexification of a real quadratic vector field whose
components are coprime over~$\C$,
with eigenvalues $\mu,\nu$ satisfying
$\mu/\nu\notin\Q^+$.
Suppose that two distinct absolutely irreducible
invariant algebraic curves $f=0$ and $g=0$ pass through~$p$.
Then both curves are smooth at~$p$, their tangent
lines are distinct, and
\[
 K_f(p)+K_g(p)=\mu+\nu=\Div X(p),\quad D(p)=0.
\]
\end{lemma}

\begin{proof}
By Lemma~\ref{lem:local}, the local analytic branches
of both curves are smooth and tangent to the
eigendirections of $DX(p)$.
Since $\mu/\nu\notin\Q^+$, the nonresonance condition
in Lemma~\ref{lem:unique-branch} holds for both
eigendirections.
Moreover, by B\'ezout's theorem, two distinct irreducible
algebraic curves cannot share a local analytic branch.
Therefore, each curve has exactly one local analytic
branch at $p$, and these branches are tangent to
different eigendirections.
By Lemma~\ref{lem:local}, their cofactor values are
$\mu$ and $\nu$, in some order. Hence
\[
 K_f(p)+K_g(p)=\mu+\nu=\Div X(p),
\]
and therefore $D(p)=0$.
\end{proof}

We first consider a pair of nonreal conjugate equilibria.
When the ratio of their eigenvalues is not a positive
rational number, the preceding lemma applies. Otherwise,
we obtain the required restrictions from the lowest-degree
homogeneous terms of the invariance equations.
A related argument for the case of a positive rational
eigenvalue ratio appears in~\cite[Proposition~15]{CGS06},
under the additional assumption that the limit cycles
are nonnested.

\begin{lemma}
\label{lem:nonreal-four}
Under the assumptions of this subsection, the vector
field cannot have four distinct simple equilibria
in $\C^2$, exactly two of which are nonreal.
\end{lemma}

\begin{proof}
Let $z,\bar z$ be the nonreal conjugate pair.
By Lemma~\ref{lem:twozeros}, both invariant curves
$f=0$ and $g=0$ contain $z$ and $\bar z$.
Indeed, if $f(z)\ne0$, then $f(\bar z)\ne0$, and
evaluating the invariance equation at these equilibria
gives $K_f(z)=K_f(\bar z)=0$, a contradiction.
The same argument applies to $g$.

Let $\mu,\nu$ be the nonzero eigenvalues of $DX(z)$.
If $\mu/\nu\notin\Q^+$, Lemma~\ref{lem:transverse-cof}
gives $D(z)=0$.
Since $D$ has real coefficients, we also have
$D(\bar z)=0$.
By~\eqref{eq:D-global}, $D$ is nonzero and has zero
time average along $\Gamma_f$.
Its two conjugate zeros contradict
Lemma~\ref{lem:affine-twozeros}.

Suppose now that $\mu/\nu\in\Q^+$, including the
case of repeated nonzero eigenvalues.
Recall that the lowest homogeneous cofactor
identity~\eqref{eq:lowest} is
$
 X_1(h_r)=K_h(z)h_r,
$
where $X_1$ is the linear part of $X$ at $z$ and
$h_r\ne0$ is the first nonzero homogeneous term in
the local expansion of the invariant polynomial $h$
at $z$.
It follows that $K_h(z)$ is an eigenvalue of the
operator induced by $X_1$ on homogeneous polynomials
of degree $r$, that is,
\[
 K_h(z)=j\mu+(r-j)\nu,
 \quad r\ge1,\quad 0\le j\le r.
\]
For a diagonal linear part
$X_1=\mu u\partial_u+\nu v\partial_v$, this follows directly from
\[
 X_1(u^jv^{r-j})=(j\mu+(r-j)\nu)u^jv^{r-j}.
\]
These monomials form a basis of the homogeneous polynomials
of degree~$r$.
This remains true when the linear part has a nontrivial
Jordan block: in this case $\mu=\nu$, and the
corresponding operator is triangular with diagonal
entries $r\mu$.
Writing $\mu=t\nu$ with $t\in\Q^+$ gives
\[
 \frac{K_h(z)}{\Div X(z)}
 =\frac{jt+r-j}{t+1}\in\Q^+.
\]
Note that
$\Div X(z)=\mu+\nu=(t+1)\nu\ne0$.
The numerator is positive since $t>0$, $r\ge1$,
and $0\le j\le r$.
Therefore, there exist $r_f,r_g\in\Q^+$ such that
\begin{equation}\label{eq:complexcof}
 K_f(z)=r_f\Div X(z),\quad
 K_g(z)=r_g\Div X(z).
\end{equation}
By conjugation, the same identities, with the same real
coefficients, hold at $\bar z$.

Finally, consider the two real affine polynomials
\[
 K_f-r_f\Div X,\quad K_g-r_g\Div X.
\]
By Lemma~\ref{lem:rank}, they are linearly independent
over $\R$.
However, both vanish at $z$ and $\bar z$
by~\eqref{eq:complexcof} and conjugation.
Thus they define the same complex affine line,
namely the unique line through $z$ and $\bar z$.
Their coefficient vectors are therefore proportional
over $\C$. Since both vectors have real coefficients,
the factor of proportionality is real.
This contradicts their linear independence over $\R$.
\end{proof}

In the case of four real equilibria, we must also take
into account the possibility of nodes with resonant
or repeated eigenvalues.
The following lemma establishes an inequality for
the cofactor values that remains valid in both cases.
Its proof relies only on the local analytic invariance
equations and provides the sign restriction on $D$
at a repelling node needed in the subsequent argument.

\begin{lemma}\label{lem:nodeineq}
Let $f=0$ and $g=0$ be two distinct reduced analytic
invariant curves of a real analytic planar vector field
$X$, with no common complex analytic branch.
If~both curves pass through a hyperbolic repelling node
$N_+$, then their cofactor values are strictly positive
at $N_+$ and
\[
 K_f(N_+)+K_g(N_+)\ge\tr DX(N_+).
\]
\end{lemma}

\begin{proof}
Write $\mu\ge\nu>0$ for the eigenvalues of $DX(N_+)$.
For $h=f,g$, let $h_r$ be the first nonzero homogeneous
term of $h$ at $N_+$, of degree $r\ge1$.
By~\eqref{eq:lowest}, $K_h(N_+)$ is an eigenvalue of
the operator induced by the linear part of $X$ on
homogeneous polynomials of degree $r$.
In a Jordan basis, this operator is triangular with
diagonal entries
$i\mu+(r-i)\nu$, $0\le i\le r$.
Thus $K_h(N_+)\ge\nu$ for both curves.
When $\mu=\nu$, this already gives the assertion.

When $\mu>\nu$, the analytic strong stable manifold of
the reversed vector field $-X$ gives a smooth invariant
branch $S$ tangent to the $\mu$-eigendirection
(see, for example,~\cite{KristiansenSzmolyan25}).
It is unique by Lemma~\ref{lem:unique-branch}.
In the reversed vector field the eigenvalue
$-\mu$ is strictly smaller than $-\nu$;
the corresponding one-dimensional strong stable manifold
is analytic and invariant, and the nonresonance condition
$j\mu-\nu\ne0$ ($j\ge2$) ensures local uniqueness.
Since the two curves have no common complex analytic
branch, one of their defining functions, say $h$,
does not vanish identically on $S$.
In a local coordinate $u$ on $S$, centered at $N_+$,
we have
\[
 X|_S=(\mu u+O(u^2))\partial_u,\quad
 h|_S=c u^\ell+O(u^{\ell+1}),
 \quad c\ne0,\quad\ell\ge1.
\]
Comparing the coefficients of $u^\ell$ in
$X(h)|_S=(K_hh)|_S$ gives
$K_h(N_+)=\ell\mu\ge\mu$: the coefficient on the left is $\ell\mu c$, while that
on the right is $K_h(N_+)c$.
The other cofactor value is at least $\nu$, and so
their sum is at least $\mu+\nu$.
\end{proof}

We next express the components $P$ and $Q$ as linear
combinations of two quadratic polynomials vanishing
at all four equilibria.
The linear factors of these polynomials will be used
to derive time-average identities along periodic orbits.

\begin{lemma}
\label{lem:four-basis}
Let a real quadratic vector field have four distinct real
finite equilibria, no invariant real affine line, and a
periodic orbit $\Gamma$ enclosing one of the equilibria $p$.
After an invertible real affine change of coordinates,
the enclosed equilibrium and the other three equilibria
can be written as
\[
 p=(0,0),\quad e_1=(1,0),\quad e_2=(0,1),\quad
 q=(\xi,\eta),\quad \xi\eta(\xi+\eta-1)\ne0.
\]
Set
\begin{equation}\label{eq:UVW}
 a=\frac{1-\xi}{\eta},\quad b=\frac{1-\eta}{\xi},\quad
 U=1-x-ay,\quad V=1-bx-y,\quad W=1-x-y.
\end{equation}
Then the two quadratic polynomials $F=-xU$ and $G=-yV$
form a basis of the space of polynomials of degree at
most two vanishing at the four equilibria. Hence
\[
 P=-m_{11}xU-m_{12}yV,\quad
 Q=-m_{21}xU-m_{22}yV,
\]
for some real constants $m_{ij}$, and
\begin{equation}\label{eq:UVflow}
 X(U)=A_{11}xU+A_{12}yV,\quad
 X(V)=A_{21}xU+A_{22}yV,
\end{equation}
for some real constants $A_{ij}$.
Moreover, $A_{12}A_{21}\ne0$.
\end{lemma}

\begin{proof}
No three of the four real equilibria are collinear.
Indeed, by the restriction argument in
Lemma~\ref{lem:three-collinear}, both $P$ and $Q$
would vanish identically on a line containing three
equilibria, making this line invariant.
We translate the enclosed equilibrium to the origin
and choose two of the other equilibria as the coordinate
points $(1,0)$ and $(0,1)$.
The fourth equilibrium then has coordinates $(\xi,\eta)$.
The conditions $\xi\ne0$, $\eta\ne0$ and $\xi+\eta\ne1$
express precisely that no three of the four equilibria
are collinear.

Let $R$ be a polynomial of degree at most two vanishing
at the four equilibria.
Since $R(p)=R(e_1)=R(e_2)=0$, we can write
\[
 R=c_3(x^2-x)+c_4xy+c_5(y^2-y).
\]
The remaining condition $R(\xi,\eta)=0$ gives
$
 \xi\eta(c_4-ac_3-bc_5)=0.
$
Since $\xi\eta\ne0$, we obtain $c_4=ac_3+bc_5$.
Thus
\[
 R=c_3(x^2-x+axy)+c_5(y^2-y+bxy)=c_3F+c_5G.
\]
The polynomials $F$ and $G$ are linearly independent,
as is clear from their coefficients of $x^2$ and $y^2$.
Hence they form a basis of the required space.
In particular, for some real constants $m_{ij}$,
\[
 P=-m_{11}xU-m_{12}yV,\quad
 Q=-m_{21}xU-m_{22}yV.
\]
The identities $X(U)=-P-aQ$ and $X(V)=-bP-Q$ give
\eqref{eq:UVflow}.
If $A_{12}=0$, then $X(U)=A_{11}xU$ would make
the line $U=0$ invariant.
Similarly, $A_{21}=0$ would make the line $V=0$
invariant.
Thus $A_{12}A_{21}\ne0$.
\end{proof}

The three lines through pairs of exterior equilibria
determine the signs of $U,V,W$ along the periodic orbit.
These signs yield a restriction on its time mean which,
together with Lemma~\ref{lem:focus-mean}, will show
that neither invariant algebraic curve can contain
the enclosed focus.

\begin{lemma}\label{lem:fourmean}
Suppose that a real quadratic vector field has four
distinct real finite equilibria, no invariant real affine
line, and a periodic orbit $\Gamma$ enclosing one of
the equilibria $p$.
Then the time mean of $\Gamma$ is different from $p$.
\end{lemma}

\begin{proof}
We use the coordinates of Lemma~\ref{lem:four-basis}.
By Lemma~\ref{lem:enclosed-equilibrium}, the other three
equilibria lie outside $\overline\Delta$.
The affine functions $U,V,W$ in~\eqref{eq:UVW} vanish
on the lines joining $e_1$ and $q$, $e_2$ and $q$,
and $e_1$ and $e_2$, respectively.
By Lemma~\ref{lem:lines}(i), none of these lines intersects
$\Gamma$.
Since none can intersect the bounded interior of $\Gamma$
without intersecting its boundary, and since
$U(p)=V(p)=W(p)=1$, we obtain
\begin{equation}\label{eq:UVWpositive}
 U>0,\quad V>0,\quad W>0\quad\text{on }\Gamma.
\end{equation}

Suppose that the time mean of $\Gamma$ is $p$, so that
$\av{x}_\Gamma=\av{y}_\Gamma=0$.
By~\eqref{eq:UVflow}, the logarithmic derivatives of
$U$ and $V$ are
\[
 X(\log U)=A_{11}x+A_{12}\frac{yV}{U},\quad
 X(\log V)=A_{21}\frac{xU}{V}+A_{22}y.
\]
Both have zero time average by periodicity.
Since $A_{12}A_{21}\ne0$, we obtain
\[
 \av{yV/U}_\Gamma=\av{xU/V}_\Gamma=0.
\]
Set $Z=U-V=(b-1)x-(a-1)y$.
It follows that
\[
 \frac{yZ}{U}=y-\frac{yV}{U},\quad
 \frac{xZ}{V}=\frac{xU}{V}-x
\]
also have zero time average.
The identity
$
 (b-1)xU-(a-1)yV=ZW
$
now gives
\[
 (b-1)\frac{xZ}{V}-(a-1)\frac{yZ}{U}
 =\frac{Z^2W}{UV}.
\]
Averaging this identity and using~\eqref{eq:UVWpositive},
we find that the continuous nonnegative function on
the right-hand side has zero time average.
Hence $Z=0$ along $\Gamma$.
However, $a=(1-\xi)/\eta\ne1$ because
$\xi+\eta\ne1$.
Thus $Z=0$ defines a straight line, which cannot
contain a periodic orbit.
This proves the lemma.
\end{proof}

We now combine the local restrictions on the cofactor
values with the time-average identities established above.
The relative positions of the saddle and the two nodes
provide information on the signs of the cofactors.
We then use this information to establish the positivity
of the coefficients $a$ and $b$, which is needed for the
subsequent application of the weighted divergence identity.

\begin{lemma}
\label{lem:fourreal-geometry}
Suppose that there exist two limit cycles as in
Theorem~\ref{thm:main} and that the vector field has
four distinct simple real affine equilibria.
Let $p$ be the enclosed focus and write
$D=K_f+K_g-\Div X$.
Then $f(p)g(p)\ne0$. After reversing time, if necessary,
we may assume that $\sigma=\tr DX(p)>0$.
There exist unique real numbers $a,b$ satisfying
\begin{equation}\label{eq:Dab}
 D=aK_f+bK_g-\sigma.
\end{equation}
Moreover, both $a$ and $b$ are strictly positive.
\end{lemma}

\begin{proof}
Translate $p$ to the origin. We first show that
neither invariant curve contains $p$.
If $f(p)=0$, then Lemma~\ref{lem:focus-mean} gives
$
 \av{x}_{\Gamma_f}=\av{y}_{\Gamma_f}=0,
$
contrary to Lemma~\ref{lem:fourmean}.
Interchanging $f$ and $g$ gives the same
contradiction if $g(p)=0$. Therefore,
$f(p)g(p)\ne0$.
Evaluating the invariance identities at the
equilibrium~$p$ now gives
$
 K_f(p)=K_g(p)=0.
$
Fix any equilibrium $p_*\ne p$. If $f(p_*)\ne0$, then
evaluating $X(f)=K_ff$ at $p_*$ would give
$K_f(p_*)=0$.
Thus $K_f$ would vanish at the two distinct
real equilibria $p,p_*$, contrary to
Lemma~\ref{lem:twozeros}.
The same argument applies to $g$.
Hence both invariant algebraic curves contain
the other three equilibria.
By Lemma~\ref{lem:enclosed-equilibrium},
these equilibria lie outside both
$\overline{\Delta_f}$ and $\overline{\Delta_g}$.

None of these three equilibria can have nonreal
eigenvalues, since Lemma~\ref{lem:local-branch}(i)
would then prevent both curves from passing
through it. Since all four equilibria are simple,
each exterior equilibrium is therefore a saddle
or a node, possibly with repeated real eigenvalues.

Moreover, there cannot be two distinct exterior saddles.
At each saddle, the two nonzero eigenvalues have
negative ratio, and Lemma~\ref{lem:transverse-cof}
gives $D=0$ at that point.
By~\eqref{eq:D-global}, however, $D$ is a nonzero
affine polynomial with zero time average along $\Gamma_f$.
Lemma~\ref{lem:affine-twozeros} excludes two distinct
zeros of $D$ at equilibria outside
$\overline{\Delta_f}$.

Berlinski\u{\i}'s theorem for four real equilibria
\cite[Theorem~7, pp.~299--300]{Coppel66} now determines
the configuration. If the four equilibria are in
convex position, then two of them are saddles.
If one lies inside the triangle formed by the other
three, then either the interior equilibrium is the
only saddle or the three vertices are saddles.
Since there is at most one saddle, there must be exactly
one, lying inside the triangle formed by $p$ and the
two nodes.

Choose affine coordinates with $p=(0,0)$,
the nodes at $N_1=(1,0)$ and $N_2=(0,1)$, and
the saddle at $S=(\xi,\eta)$. Then
$\xi>0$, $\eta>0$ and $\xi+\eta<1$.
By~\eqref{eq:nonweak-focus},
$\sigma:=\tr DX(p)\ne0$.
Reversing time if necessary, we may assume that
$\sigma>0$.

By Lemma~\ref{lem:nodeineq}, both cofactors are
strictly positive at a repelling node.
At an attracting node, applying the same lemma
to the reversed vector field $-X$, whose cofactors
are $-K_f$ and $-K_g$, shows that both cofactors
are strictly negative.
These conclusions also hold for nodes with repeated
eigenvalues.

The two nodes cannot have the same stability type.
Otherwise, both cofactors would have the same
strict sign at both nodes.
Since $K_f(p)=K_g(p)=0$, the cofactors are
homogeneous linear forms.
The relation
$ S=\xi N_1+\eta N_2$, $\xi,\eta>0$,
would then force both cofactor values at $S$
to have that same sign.
This contradicts Lemma~\ref{lem:transverse-cof},
which identifies their values at the saddle with
its two eigenvalues, which have opposite signs.
Thus one node is repelling and the other attracting.

Interchanging the coordinate axes if necessary,
we may assume that $N_+=(1,0)$ is repelling and
$N_-=(0,1)$ is attracting.
Writing the positive cofactor values at $N_+$ as
$z,r$ and the negative cofactor values at $N_-$
as $-w,-s$, we obtain
\begin{equation}\label{eq:cofnode}
 K_f=zx-wy,\quad K_g=rx-sy,\quad z,w,r,s>0.
\end{equation}
Interchanging $f$ and $g$ if necessary, we may also
assume that $K_f(S)>0>K_g(S)$. Then
\[
 u:=\xi z-\eta w>0,\quad
 v:=\xi r-\eta s<0,\quad
 H:=zs-wr>0,
\]
where the last inequality follows by multiplying
$\xi z>\eta w$ and $\eta s>\xi r$ and using
$\xi\eta>0$.

The linear forms $K_f,K_g$ are linearly independent,
and $D+\sigma$ is a homogeneous linear form because
$D(p)=-\sigma$.
Hence $D+\sigma$ has a unique expansion in the basis
$K_f,K_g$, as asserted in~\eqref{eq:Dab}.
Evaluating this identity at the saddle, where
$D(S)=0$ by Lemma~\ref{lem:transverse-cof}, and at the
repelling node, where $D(N_+)\ge0$ by
Lemma~\ref{lem:nodeineq}, gives
\[
 \sigma=au+bv,\quad
 d_+:=D(N_+)=az+br-\sigma\ge0.
\]
If $a\le0$, then the equality $\sigma=au+bv>0$,
with $u>0$ and $v<0$, forces $b<0$.
Since $z,r>0$, this would imply that
$az+br-\sigma<0$, contrary to $d_+\ge0$.
Thus $a>0$.
Averaging~\eqref{eq:Dab} along $\Gamma_g$ and using
Lemma~\ref{lem:cofactor-avg}, we obtain
$
 b\av{K_g}_{\Gamma_g}=\sigma,
$
because $\av{D}_{\Gamma_g}=0$ and
$\av{K_f}_{\Gamma_g}=0$.
Since $\sigma>0$, this also shows that $b\ne0$.

To determine the sign of $b$, let $m$ be the time mean
of $\Gamma_g$. The affine function
\[
 \ell(x,y)=\det\bigl(S-N_+,\,(x,y)-N_+\bigr)
          =\eta-\eta x-(1-\xi)y
\]
vanishes on the line through $N_+$ and $S$.
Since both $N_+$ and $S$ are exterior to the
closed periodic disk $\overline{\Delta_g}$,
Lemma~\ref{lem:lines}(i) implies that the line
joining them does not intersect~$\Gamma_g$.
Therefore, it does not intersect the bounded
interior of $\Gamma_g$ either.
Since $\ell(p)=\eta>0$, the whole cycle lies
in the positive half-plane determined by this line.
Hence
$
 \ell(m)=\av{\ell}_{\Gamma_g}>0.
$

Now consider the affine map $T=(K_f,D)$.
By~\eqref{eq:cofnode} and~\eqref{eq:Dab}, the determinant
of its linear part is
\[
 b\det(\nabla K_f,\nabla K_g)=-bH.
\]
The zero time averages of $K_f$ and $D$ along $\Gamma_g$
give $T(m)=(0,0)$, while
$T(N_+)=(z,d_+)$ and $T(S)=(u,0)$.
Since $\det(S-N_+,m-N_+)=\ell(m)$ and an affine
map multiplies determinants by the determinant of
its linear part, we obtain
\[
 -bH\ell(m)
 =\det\bigl(T(S)-T(N_+),\,T(m)-T(N_+)\bigr)
 =-u d_+.
\]
Thus $bH\ell(m)=u d_+\ge0$.
Since $H,\ell(m)>0$ and $b\ne0$, we conclude that $b>0$.
\end{proof}

Identity~\eqref{eq:Dab} motivates the introduction of a
weighted divergence involving powers of $f$ and $g$.
Since the weight may be singular on the periodic orbit
or in its bounded interior, Green's theorem cannot be
applied directly. The following lemma overcomes this
difficulty by using the flow on the invariant disk.
It is formulated for arbitrary $C^1$ planar vector
fields under suitable hypotheses.

\begin{lemma}
\label{lem:weighted-dulac}
Let $\Gamma$ be a periodic orbit of a $C^1$ planar
vector field $X$ defined on a neighborhood of
$\overline\Delta$, where $\Delta$ is the bounded
interior of $\Gamma$.
Let $f,g$ be real $C^1$ functions on such a
neighborhood, with continuous cofactors satisfying
$X(f)=K_ff$ and $X(g)=K_gg$.
Suppose that the zero sets of $f$ and $g$ in
$\overline\Delta$ are disjoint.
For each $h\in\{f,g\}$, assume that every zero
$p\in\overline\Delta$ of $h$ is regular or satisfies
\[
 c_p|z-p|^2\le |h(z)|\le C_p|z-p|^2
\]
in a neighborhood of $p$, for some $c_p,C_p>0$.
For $a,b>0$ and
$$H=\Div X+(a-1)K_f+(b-1)K_g,$$ we have
\begin{equation}\label{eq:weighted-disk-identity}
 \int_\Delta |f|^{a-1}|g|^{b-1}H\,\dd x\,\dd y=0.
\end{equation}
In particular, a periodic orbit satisfying the above
hypotheses cannot exist if $H=c$ on $\overline\Delta$
for some nonzero real constant $c$.
\end{lemma}

\begin{proof}
Set $W=|f|^{a-1}|g|^{b-1}$ on $\{fg\ne0\}$.
At a regular zero of $f$, one may use $f$ as a local
coordinate, and the finiteness of the integral
$ \int_0^\rho s^{a-1}\,\dd s$
gives the local integrability of $|f|^{a-1}$.
At a zero $p$ satisfying the quadratic bounds in the
statement, the integral
$
 \int_{B(p,\rho)}|f(z)|^{a-1}\,\dd x\,\dd y
$
is bounded by a constant times
$\int_0^\rho r^{2a-1}\,\dd r<\infty$.
Analogous estimates hold for $g$ with exponent $b$.
Since the zero sets of $f$ and $g$ are disjoint in
$\overline\Delta$, these estimates, together with
compactness, imply the integrability
of both $W$ and
$
 M=|f|^{\min(a-1,0)}|g|^{\min(b-1,0)}
$ on $\Delta$.
The zero sets have area zero, since their points are
either regular zeros or isolated zeros.

Now set
\[
 W_\varepsilon=(f^2+\varepsilon^2)^{(a-1)/2}
                 (g^2+\varepsilon^2)^{(b-1)/2}.
\]
Using the identities $X(f)=K_ff$ and $X(g)=K_gg$,
we obtain
\begin{equation}\label{eq:regularized}
 \Div(W_\varepsilon X)=W_\varepsilon\left[
 H-(a-1)K_f\frac{\varepsilon^2}{f^2+\varepsilon^2}
   -(b-1)K_g\frac{\varepsilon^2}{g^2+\varepsilon^2}
 \right].
\end{equation}
For example, the contribution from the first factor is
\[
 \frac{X\bigl((f^2+\varepsilon^2)^{(a-1)/2}\bigr)}
 {(f^2+\varepsilon^2)^{(a-1)/2}}
 =(a-1)K_f\frac{f^2}{f^2+\varepsilon^2}.
\]
The $C^1$ vector field $W_\varepsilon X$ is tangent
to $\Gamma$. Hence, by Green's theorem,
\[
 \int_\Delta\Div(W_\varepsilon X)\,\dd x\,\dd y=0
\]
(the boundary integral is zero because $W_\varepsilon X$ has no component normal to $\Gamma$).
For $0<\varepsilon\le1$, the factors of $W_\varepsilon$
with negative exponents are bounded above by the
corresponding powers of $|f|$ and $|g|$, while those
with nonnegative exponents are uniformly bounded on
$\overline\Delta$.
The expression in brackets in~\eqref{eq:regularized}
is also uniformly bounded.
Therefore, the right-hand side of~\eqref{eq:regularized}
is bounded in absolute value, almost everywhere,
by $CM$, for some constant $C>0$ independent of
$\varepsilon$, and converges to $WH$ outside the
two zero sets.
The dominated convergence theorem then gives
\eqref{eq:weighted-disk-identity}.
If $H=c\ne0$ on $\overline\Delta$, the integral
in~\eqref{eq:weighted-disk-identity} is equal to
\[
 c\int_\Delta W\,\dd x\,\dd y\ne0,
\]
since $W>0$ almost everywhere on $\Delta$.
This contradiction proves the last assertion in the lemma.
\end{proof}

\begin{proof}[Proof of Proposition~\ref{prop:simple}]
Suppose that the system has four distinct simple
complex affine equilibria.
If two of them form a nonreal conjugate pair,
then Lemma~\ref{lem:nonreal-four} gives a contradiction.
Hence all four equilibria are real.

By Lemma~\ref{lem:fourreal-geometry}, we have
$f(p)g(p)\ne0$ and, after reversing time if necessary,
there exist $a,b,\sigma>0$ satisfying~\eqref{eq:Dab}.
Since $D=K_f+K_g-\Div X$, we obtain
\[
 \Div X+(a-1)K_f+(b-1)K_g=\sigma>0.
\]

We now verify the hypotheses of
Lemma~\ref{lem:weighted-dulac}
on $\overline{\Delta_g}$.
By Lemma~\ref{lem:enclosed-equilibrium}, $p$
is the only equilibrium in $\overline{\Delta_g}$.
Every zero of $f$ or $g$ in this set is regular.
Indeed, otherwise Lemma~\ref{lem:abs-irr} would imply
that it is an equilibrium, whereas $p$ belongs to
neither invariant curve.

At a common zero of $f$ and $g$, the reduced invariant
algebraic curve $fg=0$ is singular, since
$
 \nabla(fg)=f\nabla g+g\nabla f=0.
$
By Lemma~\ref{lem:abs-irr}, any such point would
necessarily be an equilibrium of $X$.
Since $p$ is the only equilibrium in
$\overline{\Delta_g}$ and lies on neither invariant
algebraic curve, no such point can exist.

Thus the zero sets of $f$ and $g$ in
$\overline{\Delta_g}$ are disjoint, and all the
hypotheses of Lemma~\ref{lem:weighted-dulac} hold
with $c=\sigma>0$.
That lemma excludes the periodic orbit $\Gamma_g$,
giving the required contradiction.
\end{proof}

\begin{proof}[Proof of Theorem~\ref{thm:finite}]
Assertion~(i) follows from Proposition~\ref{prop:multiple}:
since the common enclosed focus is simple, the
proposition excludes any other multiple finite
equilibrium.
Assertion~(ii) is Proposition~\ref{prop:simple}.
\end{proof}

\subsection{Equilibria at infinity}\label{sec:infty-proof}

We now turn to the analysis of the quadratic homogeneous
parts of the vector field. After translating the enclosed
focus to the origin, we write $X=X_1+X_2$, where
$X_j=(P_j,Q_j)$ is the homogeneous component of degree~$j$.
The equilibrium directions at infinity in the degree-two
Poincar\'e compactification are determined by the
projective zeros of the homogeneous polynomial
\[
 C_3(x,y):=xQ_2(x,y)-yP_2(x,y).
\]

A common projective zero of $P_2$ and $Q_2$ corresponds
to a common zero of the degree-two homogenizations of
$P$ and $Q$ on the line at infinity, even when one of
these polynomials has degree less than two. Such common
zeros must be taken into account when applying B\'ezout's
theorem to determine the number of finite equilibria.
Our aim is to exclude all common projective zeros of
$P_2$ and $Q_2$, including nonreal zeros, without imposing
any restriction on the multiplicities of the zeros of~$C_3$.

We first describe how the vector field, an invariant
algebraic curve and its cofactor transform under the
change of coordinates associated with a Poincar\'e chart.
In particular, the expression for the transformed cofactor
contains a term depending on the degree of the invariant
curve, which vanishes at every common projective zero
of $P_2$ and $Q_2$.
In the following proposition, we determine the cofactor
value at such a point directly from the highest-degree
homogeneous terms of the invariance equation.

\begin{lemma}
\label{lem:infty-chart}
Write $X=X_0+X_1+X_2$, with $X_j=(P_j,Q_j)$ homogeneous
of degree $j$. In the chart $u=y/x$, $z=1/x$, let
\[
 A(u,z)=P_2(1,u)+zP_1(1,u)+z^2P_0,\quad
 B(u,z)=Q_2(1,u)+zQ_1(1,u)+z^2Q_0.
\]
Multiplying the transformed vector field by $z$ gives
the polynomial vector field
\begin{equation}\label{eq:chart}
 Y(u)=B-uA,\quad Y(z)=-zA.
\end{equation}
If $h=0$ is an invariant algebraic curve of degree $n$
with cofactor $K_h=K_{h,1}+K_{h,0}$, then
$F(u,z)=z^n h(1/z,u/z)$ is a polynomial not divisible
by $z$, and
\begin{equation}\label{eq:projectiveK}
 Y(F)=\hat K_hF,\quad
 \hat K_h=K_{h,1}(1,u)+zK_{h,0}-nA(u,z).
\end{equation}
If $q=[1:0:0]$ is a common projective zero of $P_2,Q_2$
and a simple zero of $C_3=xQ_2-yP_2$, then the
eigenvalues of $DY(0,0)$ are
$\lambda_q=\partial_u C_3(1,0)\ne0$ and $0$.
The line $z=0$ is invariant and tangent to the
$\lambda_q$-eigendirection.
\end{lemma}

\begin{proof}
Equation~\eqref{eq:chart} is the Poincar\'e chart formula
\cite[Section~5.1]{DLA06}.
The point $(u,z)$ in this chart represents $[1:u:z]$, and so $z=0$ corresponds to infinity. Direct differentiation in the original time gives $\dot u=(B-uA)/z$ and $\dot z=-A$; multiplication by $z$ removes the denominator and yields a polynomial vector field.
On $z=0$, the polynomial $F=z^nh(1/z,u/z)$ restricts
to $h_n(1,u)\not\equiv0$, where $h_n$ is the leading
homogeneous part of $h$. Hence $z$ does not divide $F$.
Since $Y=zX$ in these coordinates, the product rule gives
\[
 Y(F)=\bigl(nY(z)/z+zK_h(1/z,u/z)\bigr)F,
\]
which yields~\eqref{eq:projectiveK}.
At a common projective zero $q=[1:0:0]$ of $P_2,Q_2$,
the second row of $DY(0,0)$ is zero, and its first
diagonal entry is $\partial_u C_3(1,0)$.
Thus, whenever this zero of $C_3$ is simple, the
eigendirection corresponding to the nonzero eigenvalue
is tangent to the invariant line $z=0$.
\end{proof}

The following proposition determines the value of the
homogeneous component of degree $m-1$ of the cofactor
at a common projective zero of the leading homogeneous
parts of a vector field of degree $m$.
The result holds for polynomial vector fields of arbitrary
degree $m\ge2$ and expresses this value in terms of the
intersection multiplicity of the projective closure of
the invariant algebraic curve with the line at infinity.
This multiplicity can be determined directly from the
leading homogeneous part of its defining polynomial.
Here the intersection multiplicity with the line $z=0$ is the order of the zero of the one-variable polynomial $F(u,0)=h_n(1,u)$. A nonzero value means that the curve does not pass through the point; a simple zero means that the intersection is transverse when the curve is smooth.
For the application of the local classification
of invariant algebraic curves to projective charts, see
\cite{CGG05}.

\begin{proposition}
\label{prop:infty-cofactor}
Let $X=(P,Q)$ be a polynomial vector field of degree
$m\ge2$, and suppose that $P,Q$ are coprime over $\C$.
Denote by $P_m,Q_m$ their homogeneous components of
degree $m$, with the convention that the component is
zero if the corresponding polynomial has smaller degree.
Let $q=[1:u_0:0]$ be a common projective zero of $P_m,Q_m$,
and set
\[
 p(u)=P_m(1,u),\quad H(u)=Q_m(1,u)-up(u),\quad
 \lambda_q=H'(u_0).
\]
For an invariant algebraic curve defined by an irreducible
polynomial $h\in\C[x,y]$ of degree $n$, let $r$ be the
order of vanishing of $h_n(1,u)$ at $u_0$, with $r=0$
if $h_n(1,u_0)\ne0$. Then
\begin{equation}\label{eq:common-direction}
 (K_h)_{m-1}(1,u_0)=r\lambda_q,\quad
 (\Div X)_{m-1}(1,u_0)=\lambda_q.
\end{equation}
If $\lambda_q\ne0$, then at most one irreducible invariant
algebraic curve in the affine plane has projective
closure passing through $q$.
Moreover, if such a curve exists, its projective closure
is smooth and transverse to the line at infinity at $q$,
and hence $r=1$.
Interchanging $x$ and $y$ gives the corresponding
assertions at $[0:1:0]$.
\end{proposition}

\begin{proof}
Write $f(u)=h_n(1,u)$ and $k(u)=(K_h)_{m-1}(1,u)$.
Taking the homogeneous terms of degree $m+n-1$
in $X(h)=K_hh$ gives
\[
 P_m\partial_x h_n+Q_m\partial_y h_n=(K_h)_{m-1}h_n.
\]
At $(1,u)$, the two partial derivatives on the left-hand
side are $nf-uf'$ and $f'$, respectively, by Euler's
identity for $h_n$.
Indeed, homogeneity gives $x\partial_xh_n+y\partial_yh_n=nh_n$, and the chain rule gives $f'(u)=\partial_yh_n(1,u)$. Substituting $x=1$, $y=u$ yields the two derivatives. It follows that
$
 Hf'+npf=kf.
$
Since $H(u_0)=p(u_0)=0$, this equation determines
$k(u_0)$. Indeed, factor
$f(u)=(u-u_0)^r g(u)$ with $g(u_0)\ne0$.
Dividing by $f$ in a sufficiently small punctured
neighborhood of $u_0$, we obtain
\[
 k(u)=r\,\frac{H(u)}{u-u_0}
       +H(u)\frac{g'(u)}{g(u)}+np(u).
\]
Letting $u\to u_0$ gives $k(u_0)=rH'(u_0)$.
For the divergence, Euler's identity for $P_m$ gives
\[
 (\Div X)_{m-1}(1,u)
 =mp(u)-up'(u)+\frac{\dd}{\dd u}Q_m(1,u)
 =(m+1)p(u)+H'(u).
\]
Evaluating at $u_0$ proves the second equality
in~\eqref{eq:common-direction}.

Suppose now that $\lambda_q\ne0$.
In the same chart, let
$A=z^mP(1/z,u/z)$ and $B=z^mQ(1/z,u/z)$.
The compactified vector field $Y=z^{m-1}X$ has
components $B-uA$ and $-zA$.
On $z=0$, these components restrict to $H(u)$ and $0$,
respectively, and $A(u_0,0)=0$.
Thus the eigenvalues of $DY(u_0,0)$ are $\lambda_q$
and $0$, with the invariant line $z=0$ tangent to the
$\lambda_q$-eigendirection.

The components of $Y$ are coprime.
Indeed, away from $z=0$, this follows from the
coprimality of $P,Q$ under the invertible change
of coordinates and the multiplication of the vector
field by a nonvanishing factor.
Moreover, $z$ does not divide $B-uA$, since
$H'(u_0)\ne0$.

If the projective closure of $h=0$ passes through $q$,
its equation in this chart is
\[
 F(u,z)=z^nh(1/z,u/z)=0.
\]
The polynomial $F$ is irreducible, is not divisible
by $z$, and is invariant by the same product-rule
argument as in~\eqref{eq:projectiveK}.
An irreducible algebraic curve may have several distinct analytic branches near a singular point, but its local equation has no repeated analytic factors. Therefore, if the argument below leaves just one smooth branch, the local curve itself is smooth.

By Lemma~\ref{lem:local}, the local analytic branches
of $F=0$ at $(u_0,0)$ are smooth and tangent to the
eigendirections of $DY(u_0,0)$.
By Lemma~\ref{lem:unique-branch}, there is at most one
smooth analytic invariant branch tangent to each
eigendirection, since the eigenvalues are $\lambda_q$
and $0$, with $\lambda_q\ne0$.
The two nonresonance expressions in
Lemma~\ref{lem:unique-branch} are $j\lambda_q$ and
$-\lambda_q$ for integers $j\ge2$, and both are nonzero.
Thus the uniqueness argument remains valid when one eigenvalue is zero.
The branch tangent to the $\lambda_q$-eigendirection
is already given by the invariant line $z=0$.
Since $F$ is not divisible by $z$, no local branch
of $F=0$ can coincide with this line.
Therefore, $F=0$ has exactly one local analytic
branch, tangent to the eigendirection associated
with the zero eigenvalue.
The two eigendirections are different because the eigenvalues are distinct. Thus the remaining branch is not tangent to $z=0$; locally it can be written as $u-u_0=\phi(z)$, which gives a simple zero after restriction to $z=0$.
In particular, $F=0$ is smooth and transverse to
$z=0$, and hence
$r=1$, that is, $u_0$ is a simple zero of $F(u,0)$.

If the projective closure of another irreducible
invariant algebraic curve passed through $q$, the
same argument would show that its local analytic
branch is tangent to the eigendirection associated
with the zero eigenvalue.
By Lemma~\ref{lem:unique-branch}, the two curves
would share a local analytic branch, contradicting
B\'ezout's theorem.
Such a branch contains infinitely many common points, while two distinct irreducible projective curves have only finitely many intersections.
\end{proof}

For quadratic vector fields,~\eqref{eq:common-direction}
determines the values of the degree-one homogenizations
of the cofactors and the divergence at a common projective
zero $q$ of $P_2$ and $Q_2$.
Combining these identities with the characterization of
the time means in Corollary~\ref{cor:means}, we show that
the existence of a limit cycle on each of the two invariant
algebraic curves precludes such a common projective zero,
regardless of the relative positions of the limit cycles.
A related result for nonnested algebraic limit cycles
was established in~\cite[Lemma~12]{CGS06}.

\begin{theorem}\label{thm:infinity}
Let $X=(P,Q)$ be a real quadratic polynomial vector field
with $P,Q$ coprime over $\C$.
Suppose that each of two distinct irreducible invariant
algebraic curves contains a limit cycle.
Then $P_2$ and $Q_2$ have no nonconstant common factor
over $\C$; equivalently, they have no common projective
zero.
\end{theorem}

\begin{proof}
Let the curves have real equations $f=0$ and $g=0$,
and write $d=\Div X$.
By Lemma~\ref{lem:abs-irr}, their real irreducible
defining polynomials are absolutely irreducible.
For an affine polynomial $L(x,y)=a+bx+cy$, its
degree-one homogenization is
\[
 \tilde L(U,V,Z)=aZ+bU+cV.
\]
In particular, at a point $[1:u_0:0]$, its value on
the representative $(1,u_0,0)$ is the value $b+cu_0$
of its homogeneous linear part at $(1,u_0)$.
Since homogenization is a linear isomorphism,
Theorem~\ref{thm:rank-main} implies that
$\tilde K_f,\tilde K_g,\tilde d$
are linearly independent over $\R$.
Since their coefficients are real, they are also
linearly independent over~$\C$.

Suppose that $q$ is a common projective zero of
$P_2,Q_2$. Interchanging the coordinates if necessary,
we may write $q=[1:u_0:0]$.
Let $\lambda_q$ be as in
Proposition~\ref{prop:infty-cofactor}.
If $\lambda_q=0$, then by~\eqref{eq:common-direction}
we have
\[
 \tilde K_f(q)=\tilde K_g(q)
 =\tilde d(q)=0.
\]
Thus the three linearly independent forms would all
vanish on the nonzero vector $(1,u_0,0)$.
This is impossible, since the space of linear forms
vanishing on this vector has dimension two.
In particular, this argument also covers the case
$C_3\equiv0$.
Hence $\lambda_q\ne0$.
The same proposition shows that at most one of the
two projective curves passes through~$q$.

Suppose first that exactly one of the two projective
curves passes through $q$, say the projective closure
of $g=0$.
Its intersection with the line at infinity is transverse,
while the other projective curve does not contain $q$.
Formula~\eqref{eq:common-direction} therefore gives
\[
 \tilde K_f(q)=0,\quad
 \tilde K_g(q)=\tilde d(q)=\lambda_q.
\]
Let $m_g=(m_x,m_y)$ be the time mean of the limit
cycle on $g=0$.
By Corollary~\ref{cor:means}, the two affine polynomials
$K_f$ and $d-K_g$ vanish at $m_g$.
Therefore, their homogenizations both vanish at
$[m_x:m_y:1]$ and at $q$.
These points are distinct, since $q$ lies on the
line at infinity.
As there is a unique projective line through two
distinct points, $\tilde K_f$ and
$\tilde d-\tilde K_g$ must be proportional
over $\C$.
This contradicts the linear independence of
$\tilde K_f,\tilde K_g,\tilde d$.

Finally, suppose that neither projective curve
passes through $q$.
Then~\eqref{eq:common-direction} gives
$
 \tilde K_f(q)=\tilde K_g(q)=0.
$
Let $p$ be the unique equilibrium enclosed by the
limit cycle on $f=0$.
By Lemma~\ref{lem:enclosed-equilibrium}, the eigenvalues
of $DX(p)$ are nonreal.
By Lemma~\ref{lem:local-branch}(i), at most one of
the curves $f=0$ and $g=0$ passes through $p$.
Choose $h\in\{f,g\}$ such that $h(p)\ne0$.
Evaluating the invariance equation at $p$ gives
\[
 0=X(h)(p)=K_h(p)h(p),
\]
and hence $K_h(p)=0$.
Thus the degree-two homogenizations of $P,Q$ and
the degree-one homogenization of $K_h$ have two
distinct common zeros in the complex projective
plane: the finite point corresponding to $p$ and
the point $q$ at infinity.
This contradicts the projective two-point criterion
\eqref{eq:two-point}, completing the proof.
\end{proof}

\subsection{Combination of the two obstructions}

Combining the restrictions on finite equilibria with the
absence of common zeros of the homogenizations of $P$
and~$Q$ at infinity, we obtain a contradiction with
B\'ezout's theorem.

\begin{proof}[Proof of Theorem~\ref{thm:main}]
Suppose, by contradiction, that $X$ has two nested
algebraic limit cycles on distinct irreducible invariant
algebraic curves.
By the preceding reductions, the components $P,Q$
are coprime over $\C$, the common enclosed equilibrium
is a simple hyperbolic focus, and there is no invariant
real affine line.

By Theorem~\ref{thm:infinity}, the homogeneous parts
$P_2,Q_2$ have no common projective zero.
In particular, neither $P_2$ nor $Q_2$ is identically
zero, and hence both $P$ and $Q$ have degree two: indeed, if one were zero, the other, being a nonzero homogeneous quadratic in two complex variables, would have a projective zero, and it would be a common zero.
Thus the projective closures of the two quadratic
curves $P=0$ and $Q=0$ do not intersect on the
line at infinity.
Since $P$ and $Q$ are coprime over $\C$, B\'ezout's
theorem gives exactly four finite intersections
in $\C^2$, counted with their intersection
multiplicities.
By Theorem~\ref{thm:finite}(i), all these intersections
are simple.
At an equilibrium, the Jacobian of the map $(P,Q)$ is $DX$. Its nonzero determinant makes $P$ and $Q$ local coordinates, and so the two zero curves have intersection multiplicity one there.
Therefore, $P$ and $Q$ have four distinct simple
common zeros in $\C^2$, contradicting
Theorem~\ref{thm:finite}(ii).
This completes the proof.
\end{proof}

\section{Application to nonnested cycles on a common invariant curve}
\label{sec:same-curve}

In this section we prove Theorem~\ref{thm:same-curve}
using the single-curve case of Theorem~\ref{thm:rank-main}.
We assume throughout this section that two nonnested
limit cycles $\Gamma_-,\Gamma_+$ lie on the same real
irreducible invariant algebraic curve $f=0$ of degree $n$.
Denote their disjoint bounded interiors by $\Delta_-$
and $\Delta_+$.
The coprimality reduction preceding
Lemma~\ref{lem:nonweak-focus} also applies here:
the existence of a limit cycle forces the components
$P,Q$ of the quadratic vector field to be coprime over
$\C$.
By Lemma~\ref{lem:abs-irr}, $f$ is absolutely irreducible,
its projective closure is reduced, and the curve $f=0$
is nonsingular along both cycles.
Moreover, by Lemma~\ref{lem:enclosed-equilibrium},
each interior is convex and contains exactly one
equilibrium, denoted by $p_-$ and $p_+$, respectively.
Both equilibria have nonreal eigenvalues.

Write
\[
 K=K_f,\quad \delta=\Div X,\quad L=\delta-K.
\]
Applying Theorem~\ref{thm:rank-main} with $k=1$ gives
the linear independence of $K$ and $\delta$, as well as
the existence of a zero of $K$ in each of $\Delta_-$
and $\Delta_+$.
In particular,
\begin{equation}\label{eq:same-rank}
 H_s:=L+sK=\delta+(s-1)K\not\equiv0
 \quad\text{for every }s\in\R.
\end{equation}
By Lemma~\ref{lem:cofactor-avg}, we also have
\begin{equation}\label{eq:same-average}
 \av{L}_{\Gamma_-}=\av{L}_{\Gamma_+}=0.
\end{equation}
The key step in the proof is to establish that, for every
$s>0$, the zero line of the affine function $H_s$
intersects the bounded interiors of both limit cycles.
This geometric property allows us to derive sign
restrictions on the values of $K$ and $L$ at the exterior
equilibria and on their homogeneous parts at infinity.
We then show that the projective closure of the invariant
algebraic curve intersects the line at infinity at a
single point and obtain a lower bound on the multiplicity
of the curve at that point.
Finally, applying B\'ezout's theorem to a suitably
chosen straight line yields the desired contradiction.

\subsection{The normal form and the geometry of the two interiors}

The following lemma establishes a normal form in which
the closed regions enclosed by the two limit cycles
lie in opposite open half-planes separated by the
line $y=0$. Its derivation relies on the geometry of
the two enclosed equilibria and on the uniqueness
of limit cycles in quadratic systems with an
invariant straight line.

\begin{lemma}
After an affine change of coordinates and a nonzero
constant rescaling of time, the vector field has the form
\begin{equation}\label{eq:same-normal}
 \begin{aligned}
 P(x,y)&=Ax^2+Bxy-y^2+Cx+(v-u)y+uv,\\
 Q(x,y)&=x(ax+y),
 \end{aligned}
 \quad a,u,v>0,
\end{equation}
with $p_-=(0,-u)$ and $p_+=(0,v)$. Moreover,
\begin{equation}\label{dtrrh}
 \overline{\Delta_-}\subset\{y<0\},\quad
 \overline{\Delta_+}\subset\{y>0\}.
\end{equation}
\end{lemma}

\begin{proof}
Choose coordinates so that the line joining the two enclosed
equilibria is $x=0$ and the equilibria are located at
$(0,y_-)$ and $(0,y_+)$, with $y_-<y_+$.
Since $P$ and $Q$ have degree at most two and both vanish
at these equilibria, their restrictions to $x=0$ have
the form
\[
 P(0,y)=c_1(y-y_-)(y-y_+),\quad
 Q(0,y)=c_2(y-y_-)(y-y_+)
\]
for some real constants $c_1,c_2$.
Since both equilibria are simple, these constants cannot
both vanish. Thus, along the line $x=0$, the vector field,
where nonzero, is parallel to the fixed direction
$(c_1,c_2)$ (such a line is an isocline).
This direction must be transverse to the line $x=0$,
since otherwise this line would be invariant and its
tangent direction at either enclosed equilibrium would
be a real eigendirection of the linearization,
contradicting the fact that its eigenvalues are nonreal (see~\cite{Zegeling24}).

Taking this fixed direction as horizontal while keeping
$x=0$ as the line joining the equilibria, we can write
\[
 P(0,y)=c(y-y_-)(y-y_+),\quad
 Q(x,y)=x(a_0x+b_0y+d_0),
\]
where $c\ne0$.
Since $Q_y(0,y)=0$, the determinant of the Jacobian
matrix at either enclosed equilibrium is given by
\[
 \det DX(0,y_\pm)
 =-P_y(0,y_\pm)Q_x(0,y_\pm)>0.
\]
On the other hand,
\[
 P_y(0,y_-)=c(y_--y_+),\quad
 P_y(0,y_+)=c(y_+-y_-),
\]
so these two derivatives have opposite signs.
Therefore, $Q_x(0,y_-)$ and $Q_x(0,y_+)$ also have
opposite signs. Since
$
 Q_x(0,y)=b_0y+d_0,
$
we necessarily have $b_0\ne0$, and the second straight-line
isocline
$
 a_0x+b_0y+d_0=0
$
intersects the line $x=0$ at a point lying strictly between
the two enclosed equilibria.
Taking this intersection as the origin, we obtain
\[
 P(0,y)=c(y+u_0)(y-v_0),\quad
 Q(x,y)=x(a_0x+b_0y),
\]
where $u_0,v_0>0$. At the equilibrium $(0,-u_0)$,
we have
\[
 \det DX(0,-u_0)
 =-cb_0u_0(u_0+v_0)>0,
\]
and so $cb_0<0$.
Moreover, $a_0\ne0$. Indeed, if $a_0=0$, then the
line $y=0$ would be invariant, and the existence of
two limit cycles would contradict
\cite[Theorem~2.2]{LV18}.

We now introduce the change of coordinates and the
constant rescaling of time
\[
 y=\beta Y,\quad \tau=b_0t,
 \quad \beta^2=-\frac{b_0}{c},
\]
choosing the sign of $\beta$ so that
$a:=a_0/(b_0\beta)>0$.
The quantity $-b_0/c$ is positive because $cb_0<0$.
Both choices of sign for $\beta$ are therefore real and nonzero.
A~negative constant rescaling of time reverses the direction
of motion but preserves periodic orbits and their isolation.
In the new coordinates, the system satisfies
\[
 \frac{\dd x}{\dd\tau}
 =\frac{1}{b_0}P(x,\beta Y),\quad
 \frac{\dd Y}{\dd\tau}=x(ax+Y).
\]
The coefficient of $Y^2$ in the first component is
${c\beta^2}/{b_0}=-1$.
Since the two enclosed equilibria remain on the line
$x=0$ and lie on opposite sides of the origin,
we may denote them by $(0,-u)$ and $(0,v)$, with
$u,v>0$, interchanging their labels if necessary.
The restriction of the first component to $x=0$
is therefore
\[
 -(Y+u)(Y-v)=-Y^2+(v-u)Y+uv.
\]
Renaming $Y$ as $y$ and $\tau$ as $t$, we obtain
the normal form
\[
 P(x,y)=Ax^2+Bxy-y^2+Cx+(v-u)y+uv,\quad
 Q(x,y)=x(ax+y),
\]
as claimed in \eqref{eq:same-normal}.

It remains to establish the separation of the two
limit cycles and their bounded interiors by the
line $y=0$. In fact, we show that no periodic orbit
of the transformed vector field can intersect this line.
Suppose, by contradiction, that a periodic solution
$(x(t),y(t))$ of period $T>0$ satisfies $y(t_0)=0$
for some $t_0$. Applying the variation of constants
formula to
$
 \dot y=x(t)y+ax(t)^2,
$
we obtain
\[
 y(t_0+T)
 =a\int_{t_0}^{t_0+T}
 \exp\biggl(\int_s^{t_0+T}
 x(\sigma)\,\dd\sigma\biggl)x(s)^2\,\dd s>0.
\]
The strict inequality follows from the fact that $a>0$
and that $x(t)$ cannot vanish identically along a
nonconstant periodic solution. This contradicts
periodicity, since $y(t_0+T)=y(t_0)=0$.
Indeed, if $x(t)\equiv0$, then $\dot y=0$, and so both
coordinates are constant. Otherwise $x(s)^2$ is strictly
positive on some time interval, making the integral positive.

Therefore, each periodic orbit is entirely contained
in one of the two open half-planes determined by $y=0$.
Its bounded interior is also contained in the same
half-plane. Since $p_-\in\Delta_-$ and $p_+\in\Delta_+$,
with $p_-=(0,-u)$ and $p_+=(0,v)$, we conclude that \eqref{dtrrh} holds.
This completes the proof.
\end{proof}

We next extend the line-crossing argument of
Lemma~\ref{lem:lines} to a line intersecting both
periodic interiors.
For an affine polynomial $H$, write $H_1$ for its
homogeneous component of degree one.

\begin{lemma}
\label{lem:same-lines}
Let $H=h_1x+h_2y+h_0$ be a nonzero affine polynomial
whose zero line intersects both $\Delta_-$ and $\Delta_+$.
Then $h_1\ne0$.
At every real equilibrium $q=(x_q,y_q)$ exterior to
both closed disks, and at every real equilibrium
direction $(1,t_i)$ at infinity, one has
\begin{equation}\label{eq:same-line-signs}
 \operatorname{sgn}H(q)=\operatorname{sgn}(h_1x_q),
 \quad
 \operatorname{sgn}H_1(1,t_i)=\operatorname{sgn}h_1,
\end{equation}
and none of these values vanishes.
\end{lemma}

\begin{proof}
The two closed disks lie in opposite horizontal
half-planes, and so the line $H=0$ cannot be horizontal,
and hence $h_1\ne0$.
Parametrize this line by $z=z_0+\xi w$, where $w\ne0$
is parallel to the line.
The normal component
$
 N(\xi)=\nabla H\cdot X(z_0+\xi w)
$
is a polynomial of degree at most two.
It is not identically zero, since an invariant line
cannot intersect a periodic orbit.

The line cuts a chord in each convex disk.
The intersections with the periodic orbits are
transverse: a tangent line to the boundary of a
convex region is a supporting line and cannot
intersect its interior.
Lemma~\ref{lem:crossing-signs} therefore gives opposite
signs of $N$ at the two endpoints of each chord.
Thus $N$ has two distinct zeros, one in each of
$\Delta_-$ and $\Delta_+$, and its quadratic
coefficient is nonzero.
An exterior equilibrium on the line would give
a third zero of $N$, which is impossible.
Moreover, if $w$ were an equilibrium direction at
infinity, then $X_2(w)$ would be parallel to $w$.
Since $\nabla H\cdot w=0$, the quadratic coefficient
$\nabla H\cdot X_2(w)$ would vanish, again a
contradiction.
This proves the nonvanishing assertions.

Now choose points $r_\pm$ in the two open chords
and set
\[
 r_\pm(s)=(1-s)r_\pm+sp_\pm
          =(\xi_\pm(s),\eta_\pm(s)),
 \quad 0\le s\le1.
\]
By convexity, each point remains in its corresponding
interior, and hence $\eta_-(s)<0<\eta_+(s)$.
Omitting the dependence on $s$ in the coordinates,
the line joining these two points has the normalized
equation
\[
 A_s(x,y)=
 x-\xi_--\frac{\xi_+-\xi_-}{\eta_+-\eta_-}
 (y-\eta_-)=0.
\]
Since $\eta_+-\eta_->0$, the coefficients of $A_s$
depend continuously on $s$.
Moreover, $A_0=H/h_1$ and $A_1=x$.

For every $s\in[0,1]$, the line $A_s=0$ intersects
both $\Delta_-$ and $\Delta_+$.
By the first part of the proof, its value at any
fixed exterior equilibrium and the value of its
homogeneous linear part at any fixed real equilibrium
direction at infinity are nonzero.
By continuity, their signs are therefore independent
of $s$ and coincide with those at $s=1$, namely
the signs of $x_q$ and $1$, respectively.
Since $A_0=H/h_1$, multiplying by $h_1$ gives
\eqref{eq:same-line-signs}.
\end{proof}

\subsection{A weighted identity and the signs of the cofactors}

Fix $p=p_\pm$. If $f(p)=0$, then
\cite[Lemma~16]{CGG05} gives multiplicity two, the
cofactor value $\delta(p)$ and two conjugate tangent
lines. The quadratic term of $f$ at $p$ is a nonzero
real multiple of $|\ell|^2$, where the real and imaginary
parts of the complex linear form $\ell$ are linearly
independent. Hence this quadratic form is definite.
Indeed, the real linear map
$z-p\mapsto(\Re\ell(z-p),\Im\ell(z-p))$ is invertible, and
so $|\ell(z-p)|^2$ is bounded above and below by positive
multiples of $|z-p|^2$.
If $f(p)\ne0$, then evaluating $X(f)=Kf$ at $p$
gives $K(p)=0$. Thus,
\begin{equation}\label{eq:same-focus-values}
 \begin{cases}
 K(p)=\delta(p), \ L(p)=0, \
 \operatorname{mult}_p f=2, \ f(p)=0,\\
 K(p)=0, \ L(p)=\delta(p), \ f(p)\ne0.
 \end{cases}
\end{equation}
In the first case, the definiteness of the quadratic
term implies that there exist constants $c_p,C_p>0$
such that
\begin{equation}\label{eq:same-quadratic-bound}
 c_p|z-p|^2\le |f(z)|\le C_p|z-p|^2
 \quad\text{for all real }z\text{ sufficiently close to }p.
\end{equation}
These conclusions also hold when the trace of the
linearization is zero, since
\cite[Lemma~16]{CGG05} only requires the eigenvalues
to have nonzero imaginary parts.

\begin{proposition}
\label{prop:same-weighted}
Write
\[
 K=kx+\ell y+k_0,\quad L=jx+by+l_0.
\]
The zero lines of $K$ and $L$ intersect both open
periodic disks, and $kj>0$.
Moreover, for every $s>0$ and
$\Delta\in\{\Delta_-,\Delta_+\}$, we have
\begin{equation}\label{eq:same-weighted}
 \int_\Delta |f|^{s-1}(L+sK)\,\dd x\,\dd y=0,
\end{equation}
and the zero line of $L+sK$ intersects both interiors.
\end{proposition}

\begin{proof}
By Theorem~\ref{thm:rank-main}, the zero line of $K$
intersects both $\Delta_-$ and $\Delta_+$.
To establish the corresponding property for $L$,
recall that $L\not\equiv0$ by~\eqref{eq:same-rank}.
Since a nonzero affine polynomial cannot vanish
identically along a periodic orbit, the time-average
identities~\eqref{eq:same-average} imply that $L$
takes both positive and negative values along each
of the two limit cycles.
By continuity, it also takes both signs in each
of their bounded interiors. Therefore, its zero line
intersects both $\Delta_-$ and $\Delta_+$.
Applying Lemma~\ref{lem:same-lines} to $K$ and $L$,
we conclude that $k\ne0$ and $j\ne0$.

Apply Lemma~\ref{lem:weighted-dulac} on either disk
with the two functions $f$ and $g\equiv1$, and exponents
$s$ and~$1$.
The second function has no zeros and has cofactor zero.
By Lemmas~\ref{lem:abs-irr} and~\ref{lem:enclosed-equilibrium},
every zero of $f$ in the closed disk is regular except
possibly the enclosed equilibrium.
If this equilibrium lies on $f=0$, then
\eqref{eq:same-quadratic-bound} gives the quadratic
bounds required in Lemma~\ref{lem:weighted-dulac}.
In~\eqref{eq:weighted-disk-identity}, the weight is
therefore $|f|^{s-1}$ and the affine factor is
$\delta+(s-1)K=L+sK$.
This proves~\eqref{eq:same-weighted} for every $s>0$.

The weight is positive almost everywhere, and $H_s$
is a nonzero affine polynomial by~\eqref{eq:same-rank}.
Hence the vanishing of the integral forces $H_s$
to take both positive and negative values in each
open disk.
Therefore, its zero line intersects both interiors,
and Lemma~\ref{lem:same-lines} gives $j+sk\ne0$ for
every $s>0$.
Since $k,j\ne0$, they must have the same sign.
If their signs were opposite, then the positive number
$s=-j/k$ would satisfy $j+sk=0$, contradicting the conclusion above.
\end{proof}

\subsection{Leading coefficients and concentration at infinity}

We now apply the identities for the leading homogeneous
terms and the Poincar\'e chart transformations
established in Section~\ref{sec:infty-proof} to the
normal form~\eqref{eq:same-normal}.
Set
\[
 p(t)=P_2(1,t)=A+Bt-t^2,\quad
 h(t)=Q_2(1,t)-tp(t)=t^3-Bt^2+(1-A)t+a.
\]
Here $t=y/x$ is the slope coordinate on the line
at infinity.
Since $P_2(0,1)=-1$, the vertical direction is not
an equilibrium direction.
We shall prove directly that, under our standing
assumption of two nonnested algebraic limit cycles,
$h$ has three distinct real roots. This avoids any
additional uniqueness hypothesis on the configuration
of equilibria at infinity.

Let $w(t)=f_n(1,t)$, where $f_n$ is the leading homogeneous
part of $f$.
The leading homogeneous identity used in the proof of
Proposition~\ref{prop:infty-cofactor} becomes
\begin{equation}\label{eq:same-leading-identity}
 h(t)w'(t)=\bigl(k+\ell t-np(t)\bigr)w(t).
\end{equation}

\begin{lemma}\label{lem:same-three-directions}
The polynomial $h$ has three distinct real roots.
Moreover, $p(-a)>0$ and $k,j>0$.
\end{lemma}

\begin{proof}
We first note that $n\ge4$: the line $x=0$ passes
through both enclosed equilibria and hence intersects each
of the two disjoint ovals in at least two distinct points.
Since $f$ is irreducible and is not a line, B\'ezout's
theorem gives the claim.

Now we show that $h$ has no multiple roots. Let $t_0$ be a
real zero of $h$, and let $m_0\ge0$ denote the order
of vanishing of $w$ at $t_0$. Factoring $w$ at $t_0$
in the preceding identity gives
\[
 K_1(1,t_0)=np(t_0)+m_0h'(t_0),\quad
 L_1(1,t_0)=(3-n)p(t_0)+(1-m_0)h'(t_0),
\]
where we used that $\delta_1(1,t)=h'(t)+3p(t)$.
For the evaluation at $t_0$, write
$w(t)=(t-t_0)^{m_0}v(t)$ with $v(t_0)\ne0$.
Then $hw'/w=m_0h/(t-t_0)+hv'/v$, whose value at
$t_0$ is $m_0h'(t_0)$; this also applies when $m_0=0$.
By Lemma~\ref{lem:same-lines} and
Proposition~\ref{prop:same-weighted}, the two values
$K_1(1,t_0)$ and $L_1(1,t_0)$ are nonzero and have
the same sign. If $h'(t_0)=0$, then their product would be
$n(3-n)p(t_0)^2\le0$, a contradiction.
Every multiple root of a real cubic is real, and so all
roots of $h$ are simple.
Indeed, a nonreal multiple root would force its
complex conjugate to be a second multiple root, giving
at least four roots counted with multiplicity.

We next show that $p(-a)>0$. If $p(-a)<0$, then the quadratic
polynomial $R(\xi)=P(\xi,-a\xi)$ has positive constant
term $uv$ and negative leading coefficient, and so it
has a positive simple root $\xi_0$ with
$R'(\xi_0)<0$. Then $q=(\xi_0,-a\xi_0)$ is an
exterior saddle, because
\[
 \det DX(q)=\xi_0R'(\xi_0)<0.
\]
Thus the two eigenvalues at $q$ are real and have opposite
signs. In particular, $q$~cannot be the unique enclosed
equilibrium of either periodic disk, since those equilibria
have nonreal eigenvalues; it also cannot lie on a periodic orbit.
It is thus exterior to both closed disks.
Since $kj>0$, Lemma~\ref{lem:same-lines} gives
$K(q)L(q)>0$. But neither value vanishes, and
Lemma~\ref{lem:local} shows that they must be the
two eigenvalues of the saddle. This is a contradiction.
If $p(-a)=0$, then $h(-a)=a p(-a)=0$ and the formulas
above give
\[
 K_1(1,-a)L_1(1,-a)=m_0(1-m_0)h'(-a)^2\le0,
\]
again a contradiction. Thus $p(-a)>0$.
Since $h(-a)=a p(-a)>0$ and $h(t)\to-\infty$ as
$t\to-\infty$, there is a real root $t_*<-a$ such that $h'(t_*)>0$. All roots are simple, and so $h'(t_*)>0$.
One may take $t_*$ to be the smallest real root:
$h$ is negative to its left and changes sign at each simple
real root, and so it crosses from negative to positive there.
Also $p(t_*)=1+a/t_*>0$.
The two nonzero values $K_1(1,t_*)$ and $L_1(1,t_*)$
have the same sign, and
\[
 K_1(1,t_*)+L_1(1,t_*)=h'(t_*)+3p(t_*)>0.
\]
Therefore, they are both positive and
Lemma~\ref{lem:same-lines} gives $k,j>0$.

Suppose now that $h$ does not have three real roots.
Since its roots are simple, it has one real root $r$
and a nonreal conjugate pair $\zeta,\bar\zeta$.
Since $h(-a)=a p(-a)>0$ and $h(t)\to-\infty$ as
$t\to-\infty$, we have $r<-a$. Let
\[
 b=p(r)>0,\quad D=h'(r)=|r-\zeta|^2>0.
\]
Therefore,
$L_1(1,r)=(3-n)b+(1-m_r)D>0$, where $m_r$
is the order of $w$ at $r$. Since $n\ge4$, this
forces $m_r=0$ and
\begin{equation}\label{eq:same-complex-D}
 D>(n-3)b.
\end{equation}

Identity~\eqref{eq:same-leading-identity} also gives
$\deg w=n$: if $d=\deg w$, then
$h(t)w'(t)$ has leading term $d\,c_dt^{d+2}$,
while $(k+\ell t-np(t))w(t)$ has leading term
$n\,c_dt^{d+2}$; hence $d=n$.
Every zero of $w$ must be a zero of
$h$, since $h w'/w$ is a polynomial.
Indeed, at a zero $t_0$ of $w$ of multiplicity $r_0>0$,
the quotient $w'/w$ equals $r_0/(t-t_0)$ plus a function
analytic at $t_0$. Multiplication by $h$ can remove this pole
only if $h(t_0)=0$.
 Since
$w$ has real coefficients, $m_r=0$, and the other
roots are conjugate, it follows that $n=2m$ and
\[
 w(t)=c(t-\zeta)^m(t-\bar\zeta)^m,\quad
 m\ge2.
\]
For $m=2$ the invariant curve has degree four,
which is already excluded by \cite{CGL01} under
the hypothesis of two limit cycles. Hence $m\ge3$.
hThe separate treatment of $m=2$ is needed for the degree
comparison below: the term containing
$X_0(s)$ is separated from the lower-degree terms only when $2m-1\ge5$.

Consider the complex projective point $q=(\zeta,0)$
in the chart $(t,z)=(y/x,1/x)$, and set
$F(t,z)=z^nf(1/z,t/z)$, so that $F(t,0)=w(t)$. The chart vector field
has eigenvalues $D_\zeta=h'(\zeta)$ along the
line at infinity and $-p(\zeta)$ transverse to it.
Both are nonzero.
The tangential eigenvalue is nonzero because $h$ has
simple roots. If $p(\zeta)=0$, then
$h(\zeta)=a+\zeta=0$ would force $\zeta=-a\in\R$. Hence, the normal eigenvalue is also nonzero.
Let
$\alpha=-p(\zeta)/h'(\zeta)$.
Since the rational function $-p(t)/h(t)$ behaves as
$1/t$ at infinity, the sum of its residues at
$r,\zeta,\bar\zeta$ is~$1$.
At a simple root $t_0$ of $h$, the residue is the coefficient
of $(t-t_0)^{-1}$, namely $-p(t_0)/h'(t_0)$.
Thus, the partial-fraction expansion has coefficients
$-b/D$, $\alpha$, and $\bar\alpha$ at its three poles.
Comparing the coefficients of $1/t$ at infinity gives
$-b/D+\alpha+\bar\alpha=1$.
 Since the residue at $r$
is $-b/D$, we obtain
\[
 \Re\alpha=\frac12\left(1+\frac{b}{D}\right),
 \quad \frac12<\Re\alpha<\frac{m-1}{2m-3}<1,
\]
where the strict upper bound follows from
\eqref{eq:same-complex-D}.
The eigenvalues normalized by $D_\zeta$ are
$1,\alpha$. They lie in the Poincar\'e domain and
satisfy the nonresonance conditions (no sum $a_1+a_2\alpha$ with
$a_1,a_2\in\N_0$ and $a_1+a_2\ge2$ equals either eigenvalue).
Indeed, $1/2<\Re\alpha<1$, and so $0$
does not lie in the convex hull of $1$ and $\alpha$.
For any nonnegative integers $a_1,a_2$ with
$a_1+a_2\ge2$, the real part of
$a_1+a_2\alpha$ is greater than~$1$, and hence it is
neither $1$ nor $\alpha$. These are exactly the
required nonresonance conditions.
Thus, the
holomorphic Poincar\'e linearization theorem
\cite[Theorem~5.5]{IlyashenkoYakovenko08} gives
local coordinates $(U,V)$ in which the chart vector field is
$
 U\partial_U+\alpha V\partial_V
$
after multiplication by the nonzero constant
$D_\zeta^{-1}$.
This is a local analytic change of coordinates,
and so it preserves the branches of the curve and their intersection
multiplicities. It need not preserve straight lines, and thus why
the projective tangent line is considered separately below.
The invariant line at infinity is $V=0$ in these
coordinates. Indeed, it is tangent to the
$U$-axis, and a smooth invariant graph $V=\phi(U)$
tangent to this axis must vanish identically, since
$(j-\alpha)\phi_j=0$ for every Taylor coefficient.

The projective curve has intersection multiplicity
$m$ with $V=0$ at $q$ and is not divisible by $V$.
The invariant transverse axis $U=0$ contributes
multiplicity one if it is a component of the local
curve. Since $m\ge3$, there is a branch not equal
to either axis. Since the homogeneous polynomial defining the projective curve is irreducible,
the local equation $F=0$ has no repeated analytic factors.
In particular, if $U=0$ is a local component, then it occurs
with exponent one.
Here the germ of $F=0$ is reduced because its
projective defining polynomial is irreducible. The axis
$V=0$ is not a component of this germ. Its only possible
axial branch is therefore $U=0$, which is smooth and
has intersection multiplicity one with $V=0$.
The total intersection multiplicity is $m\ge3$,
and so at least one further, nonaxial branch must occur.
A local normalization of this branch is a parametrization
$\tau\mapsto(U(\tau),V(\tau))$ that traces the branch once
and is one-to-one away from the singular point, for sufficiently small $\tau$.
The order of a nonzero analytic function on the branch is the
exponent of its first nonzero power of~$\tau$.
Since the branch is not an axis, both $U$ and $V$ have finite
positive orders.
On its local normalization,
the invariance of the curve under the vector field implies that
\[
 \alpha=\frac{\operatorname{ord}V}{\operatorname{ord}U}
 =\frac{p_0}{q_0}
\]
with coprime positive integers $p_0,q_0$.
To justify this identity, write
$\tilde q=\operatorname{ord}U$ and
$\tilde p=\operatorname{ord}V$ on the normalization.
Restricting the diagonal field to the branch gives
$\dd V/\dd U=\alpha V/U$, and comparing leading
powers yields $\alpha=\tilde p/\tilde q$.
In lowest terms this is $p_0/q_0$. Moreover,
$\dd\log(U^{p_0}/V^{q_0})=0$ along the branch, and so
$U^{p_0}/V^{q_0}$ is constant there.
Such a branch has equation $U^{p_0}=cV^{q_0}$, $c\ne0$,
and intersection multiplicity $p_0$ with $V=0$, and
hence $p_0\le m$. Since
$1/2<\alpha<(m-1)/(2m-3)$, we have
$q_0\le2p_0-1$ and
\[
 \frac{p_0}{2p_0-1}
 \le\frac{p_0}{q_0}<\frac{m-1}{2m-3}.
\]
The function $j/(2j-1)$ is strictly decreasing for
positive integers $j$, and so $p_0\ge m$. It follows that
$p_0=m$. The strict upper bound on $\alpha$ then
implies that $q_0>2m-1-1/(m-1)$, and since
$q_0\le2m-1$, we obtain $q_0=2m-1$.
Thus this is the only branch of the projective curve
at $q$.
Its intersection multiplicity $p_0=m$ already equals
the total intersection multiplicity with $V=0$ at $q$.
Any additional branch would contribute a positive integer,
which would make the total larger than~$m$.
 By conjugation, the same holds at
$\bar q=(\bar\zeta,0)$.

The orders of $V$ and $U$ on this branch are $m$ and
$2m-1$, respectively. Its projective tangent line has
local equation $cU+O((U,V)^2)=0$, with $c\ne0$.
Every quadratic or higher term has order at least
$2m$ on the branch, and so its intersection multiplicity
with this projective line is $2m-1$.
Moreover, since $V=0$ and $z=0$ are the same smooth
invariant curve germ, $V$ and $z$ differ by a
nonvanishing analytic factor. Hence
$\operatorname{ord}z=m$ on this branch.
Let $\xi,\eta$ be the affine linear equations of these
two conjugate projective tangent lines, normalized
so that $\eta=\bar\xi$ on the real plane. They give
independent complex affine coordinates, since the
points at infinity are distinct. Along the branch
at $\bar q$, the orders of $\xi,\eta$ are $-m,m-1$,
respectively, and along the branch at $q$ they are
interchanged.
These are orders of meromorphic functions
on the local normalization; negative order means a pole.
The affine equation of a projective line is its
homogeneous linear equation divided by $z$.
At the point where the line is tangent, its numerator
has order $2m-1$, giving order $(2m-1)-m=m-1$.
At the other point at infinity the numerator does not
vanish, giving order~$-m$.

Expand $f$ as a polynomial of degree $2m$ in $\xi,\eta$.
On the branch with orders $(-m,m-1)$, a monomial
$\xi^i\eta^j$ has order $-mi+(m-1)j$. Let
\[
 M=\max\{mi-(m-1)j:\ [\xi^i\eta^j]f\ne0\}.
\]
At least two distinct monomials must attain $M$:
otherwise the unique term of lowest Laurent order
could not cancel in the identity $f=0$ along that
branch.
Indeed, substitute a local normalization
parameter into $f$: each nonzero monomial then has
a nonzero leading Laurent coefficient, and a single
term of strictly minimal order cannot cancel against
terms of larger order. Two distinct pairs with the same weight
differ by an integer multiple of $(m-1,m)$, and since their total degrees are at most $2m$, the
smaller pair has degree at most one and therefore
weight at most $m$.
To see this, write
$(i,j)=(i',j')+t(m-1,m)$ with $t\ge1$.
Since $i+j\le2m$, we have
$i'+j'\le2m-t(2m-1)\le1$.
Thus its weight $mi'-(m-1)j'$ is at most~$m$.
It follows that $M\le m$.
The conjugate branch similarly gives
$mj-(m-1)i\le m$ for every monomial of $f$.
For $i>j$, these inequalities give
$m(i-j)+j\le m$, and so the only possibility is
$(i,j)=(1,0)$. By symmetry, if $j>i$, then
$(i,j)=(0,1)$. Thus
\[
 f=G(s)+\mathcal L(\xi,\eta),\quad s=\xi\eta,
\]
where $G\in\R[s]$ has degree $m$ and
$\mathcal L(\xi,\eta)$ is a real homogeneous linear function
on the real plane.

Write $X=X_0+X_1+X_2$, $K=K_0+K_1$ and
$\delta=\delta_0+\delta_1$ in the affine
coordinates $\xi,\eta$. Comparing terms of degrees
$2m+1$ and $2m$ in $X(f)=Kf$ gives
\[
 X_2(s)=\frac{K_1}{m}s,\quad
 X_1(s)=\frac{K_0}{m}s.
\]
The second identity implies that
$X_1(\xi)=C\xi$, $X_1(\eta)=\bar C\eta$, and hence
$K_0=m\delta_0$.
To see this directly, write
$X_1(\xi)=a_{11}\xi+a_{12}\eta$ and
$X_1(\eta)=a_{21}\xi+a_{22}\eta$.
Then $X_1(\xi\eta)=a_{21}\xi^2+(a_{11}+a_{22})\xi\eta+a_{12}\eta^2$. Proportionality to $\xi\eta$ forces $a_{12}=a_{21}=0$.
The conjugacy of the coordinates on the real plane gives
$a_{22}=\bar a_{11}$.
 Similarly, the first identity
gives
\[
 X_2(\xi)=\xi(A_\ast\xi+B_\ast\eta),\quad
 X_2(\eta)=\eta(\overline{B_\ast}\xi+\overline{A_\ast}\eta).
\]
The eigenvalue ratio $\alpha=m/(2m-1)$ in the
chart $\eta/\xi=0$, $1/\xi=0$ is given by
$-A_\ast/(\overline{B_\ast}-A_\ast)$, and so
$m\overline{B_\ast}=-(m-1)A_\ast$.
Indeed, in coordinates $u=\eta/\xi$, $v=1/\xi$,
after multiplication of the transformed vector field by~$v$,
the tangential eigenvalue at $(0,0)$ is
$\overline{B_\ast}-A_\ast$ and the transverse eigenvalue is $-A_\ast$.
Their quotient is the preceeding ratio.
Taking the divergence and
using the fact that $X_2(s)=K_1s/m$ gives
$
 \delta_1=(1+1/m)K_1.
$
The linear independence of $K$ and $\delta$ implies
that $\delta_0\ne0$: otherwise $K_0=m\delta_0=0$ and
$\delta=(1+1/m)K$, contradicting
Theorem~\ref{thm:rank-main} with $k=1$.

For every integer $j$ with $2\le j\le m-1$,
comparing the homogeneous terms of degree $2j$ in
$X(f)=Kf$ gives
\[
 (j-m)\delta_0d_j=0,
\]
where $G(s)=\sum_{j=0}^m d_js^j$.
Indeed, only $X_1(d_js^j)$ and
$K_0d_js^j$ contribute at these degrees, and
$X_1(s)=\delta_0s$, $K_0=m\delta_0$.
All contributions involving $X_2$ or $X_0$ have odd
degree, except those involving the linear term
$\mathcal L$, which have degree at most two.
Since $\delta_0\ne0$, we have
$G(s)=d_ms^m+d_1s+d_0$, with $d_m\ne0$.
At degree $2m-1\ge5$, the same identity gives
$X_0(s)=0$, and hence $X_0=0$.
Here the only term of degree $2m-1$ is
$d_mm s^{m-1}X_0(s)$. Since $d_m\ne0$, this term
must vanish. Moreover, since $s=\xi\eta$ and $\xi,\eta$ are
independent affine coordinates, a constant vector field
annihilating $s$ identically must be zero.
The constant terms in $X(f)=Kf$ now give
$m\delta_0d_0=0$, and so $d_0=0$.
The terms of degree one give
$X_1(\mathcal L)=m\delta_0\mathcal L$.
Write $\mathcal L=c_1\xi+c_2\eta$. Since
$X_1(\xi)=C\xi$ and $X_1(\eta)=\bar C\eta$,
comparing the coefficients of $\xi$ and $\eta$ gives
\[
 (C-m\delta_0)c_1=0,\quad
 (\bar C-m\delta_0)c_2=0.
\]
Since $\delta_0=\operatorname{div}X_1=C+\bar C$,
both $C$ and $\bar C$ have real part $\delta_0/2$.
Moreover, since $m\ge3$ and $\delta_0\ne0$, neither can be equal to
$m\delta_0$. Thus $c_1=c_2=0$, and so $\mathcal L=0$.
The terms of degree two then give
$(1-m)\delta_0d_1=0$ and $d_1=0$.
Thus $f=d_m(\xi\eta)^m$, contradicting the absolute
irreducibility of $f$. This excludes the nonreal pair.
\end{proof}

By Lemma~\ref{lem:same-three-directions}, the roots
of $h$ are real and distinct. We write them as
$t_1<t_2<t_3$.
By Christopher's result on the leading homogeneous
part of an invariant polynomial~\cite{Christopher94}
(see also \cite[Proposition~2]{LV18}), every irreducible
factor of $f_n$ divides $yP_2-xQ_2$.
This homogeneous cubic has the three simple projective
zeros corresponding to $t_1,t_2,t_3$, and its value
at $(0,1)$ is $-1$.
Hence
\[
 f_n(x,y)=c\prod_{i=1}^3(y-t_ix)^{m_i},
 \quad c\ne0,\quad m_i\in\N_0,\quad
 \sum_{i=1}^3m_i=n.
\]
Dividing~\eqref{eq:same-leading-identity} by $w$ gives
\[
 k+\ell t=np(t)+\sum_{i=1}^3m_i\frac{h(t)}{t-t_i}.
\]
Since
\[
 \frac{h(t)}{t-t_i}
 =t^2+(t_i-B)t+t_i^2-Bt_i+1-A,
\]
comparing coefficients yields
\begin{equation}\label{eq:same-kell}
 \ell=\sum_{i=1}^3m_it_i,\quad
 k=n-B\ell+\sum_{i=1}^3m_it_i^2.
\end{equation}

In the projective chart $(t,z)=(y/x,1/x)$, let
$F(t,z)=z^nf(1/z,t/z)$ and $s_i=(t_i,0)$.
Denote by $Y$ the vector field in this chart obtained
after multiplication by $z$, and by $\hat K$ the
cofactor of $F$ for $Y$.
Since $F(t,0)=w(t)$, the integer $m_i$ is the
intersection multiplicity of $F=0$ with $z=0$ at $s_i$,
with $m_i=0$ if $F(s_i)\ne0$ (it is computed
setting $z=0$ in the local equation and counting the
order of the resulting zero in $t-t_i$).
Lemma~\ref{lem:infty-chart} gives
\[
 Y(t)=h(t)+O(z),\quad
 Y(z)=-zp(t)+O(z^2),\quad
 \hat K(t,0)=K_1(1,t)-np(t).
\]
The linearization of $Y$ at $s_i$ is triangular, with
diagonal entries $h'(t_i)$ and $-p(t_i)$.
Evaluating the polynomial identity
\[
 k+\ell t=np(t)+\sum_{j=1}^3m_j\frac{h(t)}{t-t_j}
\]
at $t_i$ gives
$
 K_1(1,t_i)-np(t_i)=m_i h'(t_i),
$
and hence $\hat K(s_i)=m_i h'(t_i)$.
Since $h'(t_i)\ne0$, we may define
$\alpha_i=-p(t_i)/h'(t_i)$.
We thus obtain
\begin{equation}\label{eq:same-infinite-values}
 \begin{aligned}
 K_1(1,t_i)&=h'(t_i)(m_i-n\alpha_i),\\
 \delta_1(1,t_i)&=h'(t_i)(1-3\alpha_i),\\
 L_1(1,t_i)&=h'(t_i)\bigl(1-m_i+(n-3)\alpha_i\bigr).
 \end{aligned}
\end{equation}
Here the middle identity follows from
$\delta=(2A+1)x+By+C$ and
$\delta_1(1,t)=h'(t)+3p(t)$, the divergence identity
already used in the proof of
Proposition~\ref{prop:infty-cofactor}.

We now show that the coefficients $k$ and $j$, which
have the same sign by Proposition~\ref{prop:same-weighted},
are both positive.
This will allow us to prove that the projective closure
of the invariant algebraic curve intersects the line
at infinity at a single point.

\begin{proposition}
\label{prop:same-concentration}
In the normal form~\eqref{eq:same-normal}, one has $k,j>0$
and
\begin{equation}\label{eq:same-concentration}
 m_1=m_3=0,\quad m_2=n,\quad
 1<\alpha_2<\frac{n-1}{n-3}.
\end{equation}
The multiplicity of the projective curve at $s_2$
is at least $n-2$.
\end{proposition}

\begin{proof}
By Lemma~\ref{lem:same-three-directions}, we have
$k,j>0$ and $r:=p(-a)>0$.
The line $x=0$ intersects each of the two disjoint ovals
twice, and so B\'ezout's theorem gives $n\ge4$.
Finally, Lemma~\ref{lem:same-lines} yields that
\begin{equation}\label{eq:same-positive-infinity}
 K_1(1,t_i)>0,\quad L_1(1,t_i)>0
 \quad(i=1,2,3).
\end{equation}

We now consider the intersections of the projective
curve with the line at infinity.
Since $h'(t_2)<0$, the positivity of $K_1(1,t_2)$
in~\eqref{eq:same-infinite-values} gives
$\alpha_2>m_2/n\ge0$.
We also have
\[
 h(-a)=ar>0,\quad h(0)=a>0,\quad
 p(t_i)=1+\frac{a}{t_i}.
\]
Since $\alpha_2>0$ and $h'(t_2)<0$, we have
$p(t_2)>0$.
The formula $p(t_2)=(t_2+a)/t_2$ implies that
$t_2$ lies outside $[-a,0]$.
The cubic $h$ is positive at both endpoints of this
interval, and so the number of its simple roots in the
interval must be even.
If two roots belonged to the interval, one of them
would necessarily be $t_2$.
It follows that all three roots lie outside $[-a,0]$,
and hence $p(t_i)>0$ for every $i$.
Since $h'(t_1),h'(t_3)>0$, we obtain
$\alpha_1,\alpha_3<0$.
The signs of the derivatives follow from
$h'(t_i)=\prod_{j\ne i}(t_i-t_j)$:
they are positive at the first and third roots and
negative at the second root.

Since $n\ge4$, the positivity of $L_1$ at these two
directions, together with~\eqref{eq:same-infinite-values},
gives
\[
 0<1-m_i+(n-3)\alpha_i<1-m_i
 \quad(i=1,3).
\]
Since $m_1,m_3$ are nonnegative integers, we must have
$m_1=m_3=0$, and hence $m_2=n$.
At $t_2$, the two positive values
in~\eqref{eq:same-positive-infinity}, together with
$h'(t_2)<0$, give
$\alpha_2>1$ and $1-n+(n-3)\alpha_2<0$.
This proves~\eqref{eq:same-concentration}.

Finally, we estimate the multiplicity of the projective
curve at $s_2$.
The identity $F(t,0)=c(t-t_2)^n$ gives intersection
multiplicity $n$ with the line at infinity.
To estimate the multiplicity
$s=\operatorname{mult}_{s_2}F$ of the curve itself (the least total degree of a nonzero homogeneous
term of the local equation at~$s_2$),
we apply the lowest-degree identity~\eqref{eq:lowest}
to $Y(F)=\hat K F$ at $s_2$.
The eigenvalues and the cofactor value at this point are
\[
 \mu=h'(t_2)\ne0,\quad
 \lambda=\alpha_2\mu,\quad
 \hat K(s_2)=n\mu.
\]
The eigenvalues are distinct because $\alpha_2>1$.
In linear coordinates adapted to the eigendirections,
the operator induced by the linear part of $Y$ on
homogeneous polynomials of degree $s$ is diagonal,
with entries
$e\mu+(s-e)\lambda$, $0\le e\le s$.
By~\eqref{eq:lowest}, the cofactor value $\hat K(s_2)$
must be one of these eigenvalues. Hence
\[
 n\mu=e\mu+(s-e)\lambda
 \quad\text{for some integer }0\le e\le s.
\]
Dividing by $\mu$ and using $\alpha_2>1$, we obtain
$
 n=e+(s-e)\alpha_2\le s\alpha_2.
$
Therefore,
\[
 s\ge\frac{n}{\alpha_2}>
 \frac{n(n-3)}{n-1}
 =n-2-\frac{2}{n-1}.
\]
Since $n\ge4$, we have $2/(n-1)<1$.
Thus $s>n-3$, and since $s$ is an integer,
we conclude that $s\ge n-2$.
\end{proof}

Note that the multiplicity estimate in
Proposition~\ref{prop:same-concentration} holds without
any nonresonance assumption at $s_2$.

\subsection{Completion of the proof}

\begin{proof}[Proof of Theorem~\ref{thm:same-curve}]
By Proposition~\ref{prop:same-concentration}
and~\eqref{eq:same-kell}, we have $\ell=nt_2\ne0$,
since $h(0)=a>0$. Thus
\[
 K(p_+)-K(p_-)=(u+v)\ell\ne0.
\]
Therefore, at least one of the enclosed equilibria,
say $p$, satisfies $K(p)\ne0$.
By~\eqref{eq:same-focus-values}, this equilibrium
belongs to $f=0$ and is a point of multiplicity two
of the curve.

Consider the projective line joining $p$ to
$s_2=[1:t_2:0]$.
Since $p$ lies in the interior of its surrounding oval,
the affine part of this line intersects the oval in
two distinct points.
The local intersection multiplicities at $p$ and $s_2$
are at least $2$ and $n-2$, respectively, since the
intersection multiplicity of a line with a curve at
a point is at least the multiplicity of the curve at
that point, provided that the line is not a component
of the curve.
Indeed, substituting a linear parametrization of the
line into a local equation of multiplicity $r$ cannot
produce a term of degree less than~$r$.
The restriction is not identically zero because the line
is not a component.
The two intersections with the oval contribute at
least one each.
These four distinct points therefore give a total
intersection multiplicity of at least
$
 2+(n-2)+1+1=n+2.
$
Since the projective curve is irreducible and has
degree $n\ge4$, the line cannot be a component of it.
B\'ezout's theorem then gives total intersection
multiplicity exactly $n$, a contradiction.
This completes the proof.
\end{proof}

\enlargethispage{1cm}

\end{document}